\documentclass[11pt,reqno,a4paper]{amsart}
\usepackage[fleqn,tbtags]{mathtools}
\usepackage{amssymb,amsthm}
\usepackage{amsmath}
\allowdisplaybreaks[3]
\usepackage[T1]{fontenc}
\usepackage{lmodern}
\usepackage[shortlabels]{enumitem}
\setlist{topsep=4pt plus 1pt minus 1pt,itemsep=2pt plus 1pt,
         parsep=0pt,partopsep=0pt}
\usepackage{microtype}
\usepackage{needspace}
\usepackage[nodisplayskipstretch]{setspace}
\usepackage{xcolor}
\usepackage[a4paper,margin=25mm]{geometry}
\AtBeginDocument{%
  \setlength{\abovedisplayskip}{8pt plus 2pt minus 2pt}%
  \setlength{\belowdisplayskip}{8pt plus 2pt minus 2pt}%
  \setlength{\abovedisplayshortskip}{3pt plus 2pt}%
  \setlength{\belowdisplayshortskip}{5pt plus 2pt minus 1pt}%
}
\usepackage[colorlinks=true,linkcolor=red,citecolor=blue,urlcolor=blue,
            hypertexnames=false]{hyperref}
\usepackage[nameinlink,capitalize,noabbrev]{cleveref}

\theoremstyle{plain}
\newtheorem{theorem}{Theorem}[section]
\newtheorem{proposition}[theorem]{Proposition}
\newtheorem{lemma}[theorem]{Lemma}
\newtheorem{corollary}[theorem]{Corollary}
\theoremstyle{remark}
\newtheorem{remark}[theorem]{Remark}

\theoremstyle{definition}

\theoremstyle{plain}

\allowdisplaybreaks[1]
\numberwithin{equation}{section}
\newcommand{\C}{\mathbb C}
\newcommand{\ddc}{dd^c}
\DeclareRobustCommand{\hessianorder}{\ensuremath{m}}
\newcommand{\SH}{\operatorname{SH}}
\title[Complex Hessian equations and applications]{Optimal integrability of \texorpdfstring{\hessianorder}{m}-subharmonic functions, complex Hessian equations and applications}

\author[K. Pang]{Kai Pang}
\address{Kai Pang: Institute of Mathematics, Academy of Mathematics and Systems Science,
Chinese Academy of Sciences, Beijing 100190, China.}
\email{pangkai@amss.ac.cn}
\author[H. Sun]{Haoyuan Sun}
\address{Haoyuan Sun: School of Mathematical Sciences\\ Beijing Normal University\\ Beijing 100875\\ P. R. China}
\email{202531130037@mail.bnu.edu.cn}
\author[Z. Wang]{Zhiwei Wang}
\address{Zhiwei Wang: Laboratory of Mathematics and Complex Systems (Ministry of Education)\\ School of Mathematical Sciences\\ Beijing Normal University\\ Beijing 100875\\ P. R. China}
\email{zhiwei@bnu.edu.cn}
\author[X. Zhou]{Xiangyu Zhou}
\address{Xiangyu Zhou: Institute of Mathematics\\ Academy of Mathematics and Systems Science\\
	and Hua Loo--Keng Key Laboratory of Mathematics\\ Chinese Academy of Sciences\\ Beijing 100190\\ P. R. China}
\email{xyzhou@math.ac.cn}

\DeclareMathOperator{\mCap}{Cap}
\newcommand{\one}{\mathbf{1}}
\theoremstyle{remark}

\theoremstyle{plain}

\begin{document}
\raggedbottom

\begin{abstract}
For $2\le m<n$, we prove B{\l}ocki's conjecture that every
$m$-subharmonic function on a domain in $\C^n$ belongs to
$L^p_{\mathrm{loc}}$ for $0<p<nm/(n-m)$. The same result holds for
$(\omega,m)$-subharmonic functions on Hermitian manifolds. As applications,
we prove existence and uniqueness of
full mass solutions to complex Hessian equations in $(\omega,m)$-big
classes and obtain relative $L^\infty$ estimates for $L^p$ densities
with $p>n/m$ on compact K\"ahler manifolds. We also prove a transcendental Morse inequality and
identify the dual of the $m$-pseudoeffective cone.
\end{abstract}
\maketitle

\section{Introduction}

For $1<m<n$, the fundamental solution of the complex $m$-Hessian operator in $\C^n$ is a constant multiple of $-|z|^{-2(n-m)/m}$. It belongs
locally to $L^p$ precisely when $0<p<P_{m,n}$, where
\[
P_{m,n}:=\frac{nm}{n-m}.
\]
B{\l}ocki \cite{Blo} proved that every $m$-subharmonic
function belongs to $L_{\mathrm{loc}}^p$ for $0<p<n/(n-m)$ and conjectured
that this holds for all $0<p<P_{m,n}$. The exponent $P_{m,n}$ also appears in a
result of Benali and Ghiloufi \cite{BG}, who showed that the
pointwise integrability exponent is at most $P_{m,n}$ whenever the
$m$-Lelong number is positive.

Dinew and Ko{\l}odziej obtained the integrability for every $0<p<P_{m,n}$ of potentials with
zero boundary values and finite Hessian mass
\cite{DK}. {\AA}hag and Czy\.z \cite[Corollary~5.8]{AC} proved that on a bounded
$m$-hyperconvex domain $\Omega$, every function in the Cegrell class
$\mathcal E_m(\Omega)$ belongs to $L^p_{\mathrm{loc}}(\Omega)$ for $0<p<P_{m,n}$. Recently, Lin \cite{Lin} obtained a related capacity criterion.

Lu and Nguy\^en \cite{LN} obtained $L^p$ integrability for $p<n/(n-m)$
on compact K\"ahler manifolds using the volume--capacity estimate
of \cite{DK}. Fang \cite{Fan26a} proved the same result on compact
Hermitian manifolds. See also \cite{KN25} for a proof via sublevel set capacities.

The pluripotential theory of complex Hessian equations was studied by
B{\l}ocki \cite{Blo}. For the variational approach, see \cite{Lu,LN},
and for further results on weak solutions of elliptic and parabolic
Hessian equations, see \cite{DL,GN,AC25,PSWZ,FLZZ26b,Sun25,KN,Sun26,KLL26}.
For the smooth theory, we refer to Li \cite{Li} for the Dirichlet
problem, to Hou--Ma--Wu and Dinew--Ko{\l}odziej \cite{HMW,DK17}
for the compact K\"ahler case, and to Zhang, Sz\'ekelyhidi, and Fang
\cite{Zha,Sze,Fan26b} for the Hermitian case.

We first prove B{\l}ocki's conjecture and extend the estimate to Hermitian metrics.

\begin{theorem}[$=$ Theorem~\ref{thm:flat-body}]\label{thm:flat}
Let $2\le m<n$,  $0<p<P_{m,n}$, and let $B\Subset D$ be bounded Euclidean
balls in $\C^n$.  Write $\beta=\ddc |z|^2$ and let $dV$ be Lebesgue measure.
Then there is a constant $C=C(n,m,p,B,D)$ such that
\begin{equation}
 \left(\int_B |u|^p\,dV\right)^{1/p}\le C\int_D |u|\,dV
\end{equation}
for every nonpositive $u\in\SH_m(D,\beta)\cap L^1(D)$. In particular,
every $m$-subharmonic function belongs to $L^p_{\rm loc}$ for $0<p<P_{m,n}$ and the constant $P_{m,n}$ is optimal.
\end{theorem}

\Needspace{6\baselineskip}
For a general Hermitian metric we obtain the following local estimate.

\begin{theorem}[$=$ Theorem~\ref{thm:metric-body}]\label{thm:metric}
Let $(X,\omega)$ be a Hermitian manifold of dimension $n$ and let $\chi$
be a smooth real $(1,1)$-form on $X$. Set $dV=\omega^n$.  Suppose that $2\le m<n$, $0<p<P_{m,n}$,
and $K$ is a compact subset of an open set $W\subset X$. Then there is a
constant $C=C(K,W,\chi,\omega,m,p)$ such that
\[
 \left(\int_K |u|^pdV\right)^{1/p}
     \le C\left(1+\int_W |u|dV\right)
\]
for every $u\in\SH_m(W,\chi,\omega)\cap L^1(W,\omega^n)$ with $u\le0$.
When $\chi=0$, the estimate holds with just $C\int_W |u|dV$
on the right-hand side. In particular, every $(\chi,\omega,m)$-subharmonic function
belongs to $L^p_{\mathrm{loc}}$ for $0<p<P_{m,n}$.
\end{theorem}

We briefly indicate the proof. For Theorem~\ref{thm:flat}, we first use Fubini's theorem to write $\int_B |u|^pdV=p\int_0^{+\infty}t^{p-1}\mbox{Vol}(B\cap\{u<-t\})dt$, where $B$ is a small coordinate ball. It
suffices to estimate $a=|E_t|:=\mbox{Vol}(E_t)$, where $E_t=B\cap\{u<-t\}$ is the level set of $u$. As in
\cite[Proposition~2.1]{DK}, take $f=1+a^{-1}\psi$ with
$0\le\psi\le1$ supported in $E_t$ and $\int_{E_t}\psi\,dV\ge a/2$, we have $\int_B(-u)f\,dV\ge t/2$ and
$\|f\|_{L^q(D)}\le C_q a^{-(1-1/q)}$. The solution of the Dirichlet problem
$H_m(v)=f\,dV$ with $v|_{\partial D}=0$ thus satisfies
$\|v\|_\infty\le C_q a^{-(1-1/q)/m}$ for $q>n/m$.

It remains to estimate $\int_B(-u)H_m(v)$. Firstly, we regard $\int_B(-u(x+h))f(x)\,dV(x)$ as a function of the small translation $h$. For each fixed $h$, an argument of Chern--Levine--Nirenberg type bounds this
integral by $C\|v\|_\infty\int-u(x+h)H_{m-1}(v)$. Using an auxiliary plurisubharmonic function $b$, we can
enlarge the discs to some radius at each time, and hence obtain the desired key estimates after $n$ times (see Proposition~\ref{prop:trace} for details). This yields
\[
 t\le C a^{-(1-1/q)/m}(1+|\log a|)^n.
\]
Taking $q$ sufficiently close to $n/m$, we can absorb the term $(1+|\log a|)^n$
and derive $|E_t|\le C_s t^{-s}$ for every $0<s<P_{m,n}$.

\smallskip
For Theorem~\ref{thm:metric}, it suffices to take $\chi=0$.
When $\sup\|G-I\|_{\mathrm{op}}$ (the operator norm) is sufficiently small, we approximate
$u_k=\max(u,-k)$ on the test balls by $m$-subharmonic functions.
Thanks to the $L^1$-convergence and Theorem~\ref{thm:flat}, we can verify the hypotheses of Shen's theorem \cite[Theorem~2.1]{Shen} for all the $u_k$,
which yields a local $L^p$ bound uniform in $k$. Now, at each point we
choose holomorphic coordinates with $G=I$ at $0$ and shrink
the ball such that the smallness condition $\sup\|G-I\|_{\mathrm{op}}<\kappa$ holds, where we get the uniform $L^p$ bound of $u_k$. Finally, we cover $K$ by
finitely many such balls and then let $k\to\infty$ to conclude the proof.

\smallskip
In the second part of this paper, we study $L^\infty$ estimates and full mass solutions for
degenerate complex Hessian equations on a compact connected K\"ahler manifold
$(X,\omega)$. The volume--capacity approach goes back to Ko{\l}odziej's
work on the complex Monge--Amp\`ere equation \cite{Kol98} and its
extensions to degenerate backgrounds \cite{EGZ09,BEGZ10}. For the
complex Hessian equation, $L^\infty$-estimates for $L^p$ densities
with $p>n/m$ were established on compact K\"ahler manifolds by Dinew--Ko{\l}odziej \cite{DK} and on compact Hermitian manifolds by Ko{\l}odziej--Nguyen \cite{KN16}. For degenerate backgrounds, Guo--Phong--Tong--Wang \cite{GPTW} obtained
relative $L^\infty$-estimates in nef classes, and Guedj and Lu \cite{GL} obtained
bounded solutions for semipositive big forms. In
\cite{PSWZ}, the authors obtained bounded solutions on compact Hermitian manifolds for nef classes which admit only bounded $(\chi,\omega,m)$-subharmonic potentials. Recently, Fu--Li--Zhang--Zhang
\cite{FLZZ26b} obtained relative $L^\infty$ estimates in $m$-nef classes of positive Hessian mass.

A general smooth closed real $(1,1)$-form $\chi$ may admit only
unbounded $(\chi,\omega,m)$-subharmonic potentials. A longstanding question is whether
one can obtain a uniform $L^\infty$ estimate relative to the envelope
$V_{\chi,m}$ for such highly degenerate backgrounds. Using Theorem~\ref{thm:metric}, we answer this question
affirmatively for $(\omega,m)$-big classes and $L^p$ densities with
$p>n/m$.

Let $1<m<n$, and let $\chi$ be a smooth closed real $(1,1)$-form with
$\SH_m(X,\chi,\omega)\ne\varnothing$. We write
$dV=\omega^n$ and $\mbox{Vol}_\omega(E)=\int_E dV$. Denote the corresponding
non-$m$-polar Hessian measure of $u$ by
$H_{\chi,m}(u)=\langle(\chi+\ddc u)^m\rangle\wedge\omega^{n-m}$ (see Section~\ref{sec:products}), and set
\begin{equation}\label{eq:VM}
 V=V_{\chi,m}:=\big(\sup\{v\in\SH_m(X,\chi,\omega):v\le0\}\big)^*,
 \qquad M=M_\chi:=\int_X H_{\chi,m}(V).
\end{equation}
We say that $[\chi]$ is \textit{$(\omega,m)$-big} if $M_\chi>0$.
A potential $u\in\SH_m(X,\chi,\omega)$ has minimal singularities
if $V-C\le u\le V+C$ for some constant $C$, and has full mass if
$\int_X H_{\chi,m}(u)=M$. We first establish existence and uniqueness
of full mass solutions.

\begin{theorem}[$=$ Theorem~\ref{prop:exist}]\label{intro-prop:exist}
Assume that $[\chi]$ is $(\omega,m)$-big. For every positive Radon
measure $\mu$ on $X$ that vanishes on $m$-polar sets and satisfies
$\mu(X)=M$, there exists a unique $u\in\SH_m(X,\chi,\omega)$ such that
\[
 H_{\chi,m}(u)=\mu,\qquad \sup_X u=0.
\]
\end{theorem}

For a Borel set $E\subset X$, define
\begin{equation}\label{eq:capdef}
 \mCap_{m,\chi,\omega}(E)
 :=\sup_{\substack{v\in\SH_m(X,\chi,\omega)\\ V-1\le v\le V}}
       \int_E H_{\chi,m}(v).
\end{equation}
Note that each candidate in the supremum has full mass by Lemma~\ref{lem:mass}. Thus $\mCap_{m,\chi,\omega}(X)=M$. 

Combining Theorems~\ref{thm:metric} and~\ref{intro-prop:exist},
we obtain the following volume--capacity estimate.

\begin{theorem}[$=$ Theorem~\ref{th:cap-body}]\label{th:cap}
Suppose that $[\chi]$ is $(\omega,m)$-big. For every $1<a<n/(n-m)$ there is a constant
$C_a=C_a(X,\omega,m,n,\chi,a)$ such that
\begin{equation}
                   \mbox{Vol}_\omega(E)\le C_a\left(\frac{\mCap_{m,\chi,\omega}(E)}{M}\right)^a
\end{equation}
for every Borel set $E\subset X$.
\end{theorem}

Theorem~\ref{th:cap} yields the following relative $L^\infty$ estimate.

\begin{theorem}[$=$ Theorem~\ref{th:main-body}]\label{th:main}
Suppose that $[\chi]$ is $(\omega,m)$-big, $p>n/m$, $0\le g\in L^p(X,dV)$ and
$\int_Xg\,dV=1$. Then there is a unique normalized $u\in\SH_m(X,\chi,\omega)$ solving
$H_{\chi,m}(u)=Mg\,dV$ such that
\begin{equation}
 V-C\le u\le V\quad\text{on }X,
\end{equation}
where $C$ depends only on $(X,\omega),\chi,m,n,p$ and the upper bound of
$\|g\|_{L^p(dV)}$.
\end{theorem}

\smallskip
In the last part of this paper, we study the geometry of
$(\omega,m)$-big classes. The key step is the following existence
theorem for subsolutions, where we use Theorem~\ref{intro-prop:exist} to
solve auxiliary Hessian equations in $[\chi]$ and construct a
subsolution in $[\chi-B]$.

\begin{theorem}[$=$ Theorem~\ref{th:hessian-subsolution}]\label{intro:hessian-subsolution}
Let $B\in\overline{\Gamma_m(\omega)}$ be a smooth closed real
$(1,1)$-form and let $f>0$ be a smooth function on $X$. If
\[
 \int_X H_{\chi,m}(V)
 \ge m\int_X\langle(\chi+\ddc V)^{m-1}\rangle
                 \wedge B\wedge\omega^{n-m}+\int_X f\,dV,
\]
then there exists $u\in\SH_m(X,\chi-B,\omega)$ such that
\[
 H_{\chi-B,m}(u)\ge f\,dV,\qquad \sup_Xu=0.
\]
\end{theorem}

Taking $B=\delta\omega$ with $\delta>0$ small and $f$ constant in
Theorem~\ref{intro:hessian-subsolution}, we see that every real $(1,1)$-class with
positive Hessian mass contains an $m$-K\"ahler current in the sense
of \cite[Definition~2.4]{FLZZ26b}. For $m=n$, see
\cite{Bou02,BEGZ10}. The cones used below are defined in
Section~\ref{sec:hessian-geometry}.

\Needspace{7\baselineskip}
\begin{theorem}[$=$ Theorem~\ref{th:big-body}]\label{th:big}
Let $(X,\omega)$ be a compact connected K\"ahler manifold, $1<m<n$,
and let $\chi$ be a smooth closed real $(1,1)$-form with
$\SH_m(X,\chi,\omega)\ne\varnothing$. The following are equivalent:
\begin{enumerate}[(i)]
\item $M_\chi=\int_X H_{\chi,m}(V)>0$.
\item $\SH_m(X,\chi-\delta\omega,\omega)\ne\varnothing$ for some $\delta>0$.
\item $[\chi]\in\operatorname{Int}\operatorname{Psef}_m$.
\end{enumerate}
\end{theorem}

For $\alpha=[\chi_\alpha]\in\operatorname{Psef}_m$, write
$V_\alpha=V_{\chi_\alpha,m}$ and set
\[
 \Theta_\alpha
 :=\big[\langle(\chi_\alpha+\ddc V_\alpha)^{m-1}\rangle
                 \wedge\omega^{n-m}\big]\in H^{n-1,n-1}(X,\mathbb R),
\]
which is well-defined thanks to Lemma~\ref{lem:hessian-product-closed} below. We define $\int_XH_{\chi,m}(V)=0$ if $[\chi]\notin\operatorname{Psef}_m$.

When $\chi=\chi_\alpha$, the term $m\int_X\langle(\chi+\ddc V)^{m-1}\rangle\wedge B\wedge\omega^{n-m}$ in
Theorem~\ref{intro:hessian-subsolution} reduces to
$m[B]\cdot\Theta_\alpha$. Taking $f$ to be constant, we obtain
the following analogue of the transcendental Morse inequality for $m$-nef classes.

For $m=n$, the transcendental Morse inequality for two nef classes was conjectured by
Boucksom--Demailly--P\u{a}un--Peternell
\cite{BDPP13}. It was proved by
Witt Nystr\"om \cite{WN19} on projective manifolds and by
Tosatti \cite{Tos26} on arbitrary compact K\"ahler manifolds.

\begin{theorem}[$=$ Theorem~\ref{th:hessian-morse}]\label{intro:hessian-morse}
Let $\alpha\in\operatorname{Big}_m$ and $\beta\in\operatorname{Nef}_m$.
For every $t\ge0$,
\[
 \int_X H_{\chi_{\alpha-t\beta},m}(V_{\alpha-t\beta})
 \ge \int_X H_{\chi_\alpha,m}(V_\alpha)-mt\,\beta\cdot\Theta_\alpha.
\]
In particular, if $\alpha,\beta\in\operatorname{Nef}_m$, then
\[
 \int_X H_{\chi_{\alpha-\beta},m}(V_{\alpha-\beta})
 \ge\int_X\alpha^m[\omega]^{n-m}
       -m\int_X\alpha^{m-1}\beta[\omega]^{n-m}.
\]
\end{theorem}

If $\int_X\alpha^m[\omega]^{n-m}-m\int_X\alpha^{m-1}\beta[\omega]^{n-m}>0$, then $\alpha-\beta$ is $m$-big by Theorem~\ref{th:big}. For $m=n$, this bigness criterion was
proved by Popovici \cite{Pop16}.

The duality between the pseudoeffective cone of divisors and the
movable cone of curves was established by Boucksom--Demailly--P\u{a}un--Peternell
\cite{BDPP13} on projective manifolds. They further conjectured that
this duality holds for arbitrary real $(1,1)$-classes on compact
K\"ahler manifolds, a conjecture subsequently proved by
Witt Nystr\"om \cite{WN19} in the projective case and recently
by Tosatti \cite{Tos26} in full generality.

When $m=n$ and $\alpha$ is big, $\Theta_\alpha$ coincides with
the non-pluripolar product $\langle\alpha^{n-1}\rangle$
\cite{BEGZ10}. On a smooth projective variety, Lehmann and Xiao
\cite{LX19} showed that every class in the interior of the movable
cone of curves can be written as $\langle\alpha^{n-1}\rangle$
for some big and movable divisor class $\alpha$. As observed in
\cite{LX19}, their result extends to compact K\"ahler manifolds
assuming the transcendental Morse inequality, now established
by Tosatti \cite{Tos26}. In the Hessian setting, Theorem~\ref{intro:hessian-morse}
allows us to compute the first variation of the Hessian mass
and obtain an analogous characterization of the dual of the
$m$-pseudoeffective cone.

\Needspace{10\baselineskip}
\begin{theorem}[$=$ Theorem~\ref{th:hessian-duality}]\label{intro:hessian-duality}
The dual of the $m$-pseudoeffective cone is
\[
 \operatorname{Psef}_m^\vee
   =\overline{\{\Theta_\alpha:\alpha\in\operatorname{Big}_m\}} .
\]
Every interior point of this dual cone equals $\Theta_\alpha$ for some
$\alpha\in\operatorname{Big}_m$. On $\operatorname{Big}_m$ the function
$\alpha\mapsto\int_X H_{\chi_\alpha,m}(V_\alpha)$ is $C^1$ and, for every $\kappa\in H^{1,1}(X,\mathbb R)$, satisfies
\[
 \left.\frac{d}{ds}\right|_{s=0}\int_X H_{\chi_{\alpha+s\kappa},m}(V_{\alpha+s\kappa})
 =m\,\kappa\cdot\Theta_\alpha,\qquad
 \alpha\cdot\Theta_\alpha=\int_X H_{\chi_\alpha,m}(V_\alpha).
\]
\end{theorem}

In fact, the Hessian mass is continuous on $H^{1,1}(X,\mathbb R)$ and
$C^{1,1}_{\rm loc}$ on $\operatorname{Big}_m$
(see Lemma~\ref{lem:hessian-volume-concavity} and
Corollary~\ref{cor:hessian-morse-c11}).

\Needspace{12\baselineskip}
\smallskip
\noindent\emph{Related work.} This a revised version of \cite{PSWZv1}, including applications of our main results on degenerate Hessian equations, e.g. Theorem \ref{intro-prop:exist} and Theorem \ref{th:main}. 
While this revision was completed, Gao Chen communicated to us his joint interesting paper \cite{CLNQ26}.  We found that, by quite
different methods, we both obtained versions of the transcendental
Morse inequality (Theorem \ref{intro:hessian-morse} above and \cite[Theorem 7.2]{CLNQ26}) and a duality theorem for the $m$-pseudoeffective
cone (Theorem \ref{intro:hessian-duality} above and \cite[Theorem 1.4]{CLNQ26}). 
Their approach is based on a bimeromorphic Hessian volume defined in terms
of intersection numbers on modifications of $X$, while ours is
purely analytic and relies on the solvability of complex Hessian
equations in $(\omega,m)$-big classes. Meanwhile, combining their results with our existence and
$L^\infty$ estimates in \cite[Theorem~1.5]{PSWZv1}, they also give a proof of our claimed result (\cite[Remark 1.6]{PSWZv1}), and  identify their bimeromorphic Hessian volume with our Hessian mass of the envelope. 
It is particularly interesting that the two approaches lead to equivalent descriptions of the dual cone. Indeed, comparing Theorem~\ref{intro:hessian-duality} with
\cite[Theorem~1.4]{CLNQ26}, we see that the $m$-movable cone
defined in \cite{CLNQ26} in terms of modifications of $X$
coincides with $\overline{\{\Theta_\alpha:\alpha\in\operatorname{Big}_m\}}$ in Theorem \ref{intro:hessian-duality} .
We are grateful to Gao Chen for kindly sharing their manuscript
with us.

\subsection*{Organization of the paper}
After the preliminaries in Section~2, we prove a mixed Hessian
estimate in Section~3 and use it to establish
Theorems~\ref{thm:flat} and~\ref{thm:metric} in Sections~4 and~5.
Section~\ref{sec:applications} is devoted to complex Hessian
equations and the proofs of Theorems~\ref{intro-prop:exist}--\ref{th:main}.
We prove Theorem~\ref{intro:hessian-subsolution} in
Section~\ref{sec:hessian-subsolutions} and derive
Theorems~\ref{th:big}--\ref{intro:hessian-duality} in
Section~\ref{sec:hessian-geometry}.

\subsection*{Acknowledgements}
This research is supported by the National Key R\&D Program of China
(Grant Nos.~2021YFA1002600 and 2021YFA1003100). Z.~Wang and X.~Zhou
are partially supported by grants from the National Natural Science
Foundation of China (NSFC) (Nos.~12571085 and 12288201), respectively.
Z.~Wang is also supported by the Fundamental Research Funds for the
Central Universities. 

\subsection*{AI Disclosure.}
During the preparation of this work, AI assisted mainly in developing the proof of Proposition~\ref{prop:trace}, building on the authors' key idea of using auxiliary complex Hessian equations to resolve B{\l}ocki's conjecture.

\section{Preliminaries for the integrability theorem}

% \subsection{Hessian measures and the Dirichlet estimate}

We use $d^c=\tfrac i2(\bar\partial-\partial)$, so that
$\ddc=i\partial\bar\partial$. Let $(X,\omega)$ be a Hermitian manifold of complex dimension $n$, we denote by
$\Gamma_m(\omega)$ to be the open cone of smooth real $(1,1)$-forms $\alpha$ with 
$$
\alpha^j\wedge\omega^{n-j}>0,\qquad 1\leq j\leq m,
$$
which we call the $(\omega,m)$-positive cone. We denote its closure by
$\overline\Gamma_m(\omega)$. 

Let $W\subset X$ be open, and let $\chi$ be a smooth real $(1,1)$-form
on $W$. Following \cite{GN,PSWZ}, we say
that $u\in L^1_{\mathrm{loc}}(W)$ is $(\chi,\omega,m)$-subharmonic (write $u\in \SH_m(W,\chi,\omega)$) if
\[
 (\chi+\ddc u)\wedge\alpha_1\wedge\cdots\wedge\alpha_{m-1}
              \wedge\omega^{n-m}\ge0
\]
in the sense of currents for every choice of smooth
$\alpha_1,\ldots,\alpha_{m-1}\in\Gamma_m(\omega)$, and if
\[
 u(x)=\lim_{r\downarrow0}\operatorname*{ess\,sup}_{B(x,r)}u
 \qquad (\forall x\in W).
\]
Here $B(x,r)$ is a coordinate ball and the essential supremum is
taken with respect to $\omega^n$.  We also write
$\SH_m(W,\omega)=\SH_m(W,0,\omega)$ and call these functions $(\omega,m)$-subharmonic. When $u$ is $C^2$, $u\in\SH_m(W,\chi,\omega)$ if and only if $\chi+\ddc u\in\overline\Gamma_m(\omega)$ pointwise.

We recall G{\aa}rding's inequality \cite{Gar}. For
$\alpha_1,\ldots,\alpha_m\in\overline\Gamma_m(\omega)$, we have
\[
 \alpha_1\wedge\cdots\wedge \alpha_m\wedge\omega^{n-m}\ge0.
\]
In particular, $\alpha_1\wedge\cdots\wedge \alpha_{m-1}\wedge\omega^{n-m}$
is positive by taking $\alpha_m=i\xi\wedge\bar\xi$ (cf. \cite[Proposition~2.1]{Blo}).

Following \cite{KN}, for $v\in\SH_m(W,\omega)\cap L_{\mathrm{loc}}^\infty(W)$, we define inductively
\[
 (\ddc v)^j=\ddc\bigl(v(\ddc v)^{j-1}\bigr),\qquad 1\le j\le m.
\]
These are real currents of order zero whose coefficients are signed Radon measures when $1\le j\le m-1$. Furthermore, $(\ddc v)^m$ is a real $(m,m)$-current and $(\ddc v)^m\wedge\omega^{n-m}$ defines a positive Radon measure.
For $u\in\SH_m(W,\chi,\omega)\cap L_{\mathrm{loc}}^\infty(W)$, choose a local coordinate chart $U$ and a
smooth function $\rho$ on $U$ with $\ddc\rho\ge\chi$. Then
$u+\rho\in\SH_m(U,\omega)$, and the Hessian measure is defined by
\[
 H_{\chi,m}(u):=(\chi+\ddc u)^m\wedge\omega^{n-m}
 =\sum_{j=0}^m\binom mj
   (\ddc(u+\rho))^j\wedge(\chi-\ddc\rho)^{m-j}\wedge\omega^{n-m}.
\]
These local expressions are independent of $\rho$ and define a
positive Radon measure on $W$. For more details, we refer the reader to \cite{KN} and \cite{PSWZ}.
When the background metric $\omega$ is the flat metric $\beta:=dd^c|z|^2$, we simply write
\[
 H_j(v)=(\ddc v)^j\wedge\beta^{n-j},\qquad 1\le j\le m.
\]
We first state a probably well-known lemma:

\begin{lemma}\label{lem:dirichlet}
Let $D$ be a bounded Euclidean ball, and let $f>0$ be smooth on $\overline D$. The Dirichlet problem
\[
    H_m(v)=f\,dV\quad\hbox{in }D,\qquad v|_{\partial D}=0
\]
has a nonpositive solution $v\in \SH_m(\overline D,\beta)\cap C^\infty(\overline D)$. For $q>n/m$ and $1\le j<m$, we have the following uniform estimates:
\begin{align}
   \|v\|_{L^\infty(D)} &\le C_{q,D}\|f\|_{L^q(D)}^{1/m},
       \label{eq:dirichlet-sup}\\
   \int_D H_j(v)&\le C_{D,j}\left(\int_D f\,dV\right)^{j/m}.
       \label{eq:dirichlet-mass}
\end{align}
\end{lemma}

\begin{proof}
The existence of $v$ follows from the work of Li \cite[Theorem~1.3]{Li}, while the standard comparison principle yields $v\le0$.
Using the stability estimate (cf. \cite[Theorem~2.8]{DK}) we easily get
\eqref{eq:dirichlet-sup}.

We now prove \eqref{eq:dirichlet-mass}. We can assume that $D:=B(0,R)$, and set
$\varrho=|z|^2-R^2$. Let $\iota:\partial D\hookrightarrow\overline D$ be the inclusion. Then, we have $\iota^*dv=\lambda\iota^*\,d\varrho$ because $v|_{\partial D}=0$, where $\lambda\ge0$ is a non-negative function since $v\le0$ in $D$. 
Taking the $(1,0)$- and $(0,1)$-parts of
$dv=\lambda\,d\varrho$ along $\partial D$ gives
$\partial v=\lambda\,\partial\varrho$ and
$\bar\partial v=\lambda\,\bar\partial\varrho$ there. By the definition
of $d^c$, we can write
\[
 \iota^*d^cv
 =\frac{i}{2}\iota^*(\bar\partial v-\partial v)
 =\lambda\,\frac{i}{2}\iota^*(\bar\partial\varrho-\partial\varrho)
 =\lambda\,\iota^*d^c\varrho.
\]
Since $\ddc\varrho=\beta$, we can further write
\[
 \begin{aligned}
 \iota^*(\ddc v)
 &=d_{\partial D}(\iota^*d^cv)
   =d_{\partial D}(\lambda\,\iota^*d^c\varrho)\\
 &=d_{\partial D}\lambda\wedge\iota^*d^c\varrho
   +\lambda\,\iota^*\beta.
 \end{aligned}
\]
For $1\le j\le m$, we can now use Stokes' theorem to compute
\begin{align*}
 \int_D H_j(v)
 &=\int_D d\bigl(d^cv\wedge(\ddc v)^{j-1}\wedge\beta^{n-j}\bigr)\\
 &=\int_{\partial D}
   \iota^*d^cv\wedge\bigl(\iota^*(\ddc v)\bigr)^{j-1}
     \wedge(\iota^*\beta)^{n-j}\\
 &=\int_{\partial D}
   \lambda\,\iota^*d^c\varrho
   \wedge\bigl(d_{\partial D}\lambda\wedge\iota^*d^c\varrho
                +\lambda\,\iota^*\beta\bigr)^{j-1}
   \wedge(\iota^*\beta)^{n-j}\\
 &=\int_{\partial D}
   \lambda^j\,\iota^*(d^c\varrho\wedge\beta^{n-1})\\
 &=\int_{\partial D}\lambda^j\,d\mu,
 \qquad d\mu=\iota^*(d^c\varrho\wedge\beta^{n-1}).
\end{align*}
Finally, we apply H\"older's inequality and use $H_m(v)=f\,dV$ to obtain
\begin{align*}
 \int_D H_j(v)
 &=\int_{\partial D}\lambda^j\cdot 1\,d\mu\le
 \left(\int_{\partial D}(\lambda^j)^{m/j}\,d\mu\right)^{j/m}
 \left(\int_{\partial D}1\,d\mu\right)^{1-j/m}\\
 &=\mu(\partial D)^{1-j/m}
   \left(\int_D H_m(v)\right)^{j/m}\\
 &=\mu(\partial D)^{1-j/m}
   \left(\int_D f\,dV\right)^{j/m}.
\end{align*}
Since $\mu$ depends only on $D$ and $\beta$, we have finished the proof of \eqref{eq:dirichlet-mass}.
\end{proof}

\section{A key estimate for the mixed Hessian measure}

The proof of the following lemma follows the classical argument from the Chern--Levine--Nirenberg inequality, cf. \cite[Chapter III, Proposition~3.11]{Dem}.

\begin{lemma}\label{lem:cutoff}
Let $K\Subset V\Subset W\subset\mathbb C^n$, with $K$ compact and
$V,W$ open and let $1\le m\le n$. Let $w,v,b$ be smooth $m$-subharmonic functions
on $W$. Suppose that $w\le0$ and
$-M\le b\le0$ for some $M>0$. Then
\[
 \int_K(-w)\,\ddc b\wedge(\ddc v)^{m-1}\wedge\beta^{n-m}
 \le C_{K,V}M\int_V(-w)\,(\ddc v)^{m-1}\wedge\beta^{n-m+1}.
\]
\end{lemma}

\begin{proof}
Set $S=(\ddc v)^{m-1}\wedge\beta^{n-m}$. Thanks to G{\aa}rding's
inequality \cite{Gar}, $S,\ddc w\wedge S$, and
$\ddc b\wedge S$ are closed positive currents. Choose $\zeta\in C_c^\infty(V)$ with $0\le\zeta\le1$ and $\zeta=1$
near $K$. Put $a=2+b/M$, so that $1\le a\le2$. Observe that
\begin{align*}
 \ddc(\zeta^2a^2)
 &=\frac{2\zeta^2a}{M}\,\ddc b
   +2\zeta a^2\,\ddc\zeta-6a^2\,d\zeta\wedge d^c\zeta\\
 &\quad+2(\zeta\,da+2a\,d\zeta)
         \wedge(\zeta\,d^ca+2a\,d^c\zeta)\\
         &\geq \frac{2\zeta^2a}{M}\,\ddc b
   +2\zeta a^2\,\ddc\zeta-6a^2\,d\zeta\wedge d^c\zeta.
\end{align*}
Since $\ddc b\wedge S\ge0$ and $\zeta=1$ on $K$, it follows that
\[
 \ddc(\zeta^2a^2)\wedge S
 \ge \frac{2}{M}\mathbf 1_K\,\ddc b\wedge S
       -C_{K,V}\mathbf 1_V\,\beta\wedge S.
\]
Multiplying by $-w$ and integrating, we can write
\begin{align*}
 \frac{2}{M}\int_K(-w)\,\ddc b\wedge S
 &\le C_{K,V}\int_V(-w)\,\beta\wedge S
      +\int_W(-w)\,\ddc(\zeta^2a^2)\wedge S\\
 &= C_{K,V}\int_V(-w)\,\beta\wedge S
      -\int_W\zeta^2a^2\,\ddc w\wedge S\\
 &\le C_{K,V}\int_V(-w)\,\beta\wedge S,
\end{align*}
which completes the proof.
\end{proof}

The following is our key estimate, which will be used to control the volume of
$\{u<-t\}$ for large $t$ and thereby prove $L^p_{\mathrm{loc}}$ integrability of $m$-subharmonic functions.

\begin{proposition}\label{prop:trace}
Let $D\subset\mathbb C^n$ be a bounded open set, let $B\Subset D$
be open, and let $2\le m<n$. Let $u\le0$ and $v\le0$ be smooth
$m$-subharmonic functions on $D$, with $u\in L^1(D)$ and $v\in L^\infty(D)$.
Write
\[
 H_m(v)=f\,dV,\qquad H_{m-1}(v)=\nu,
\]
and suppose that $f\in L^\infty(D)$ and $\nu(D)<\infty$. Then there exists
a constant $C=C(B,D,n,m)$ such that
\begin{equation}\label{eq:flat-trace}
 \int_B(-u)f\,dV
 \le C\left[
  1+\|v\|_{L^\infty(D)}\nu(D)
       \bigl(1+\log(1+\|f\|_{L^\infty(D)})\bigr)^n
 \right]\int_D(-u)\,dV .
\end{equation}
\end{proposition}

\begin{proof}
Write $U=-u$, $M=\|v\|_{L^\infty(D)}$, and $Q=\|f\|_{L^\infty(D)}$.
If $M=0$, the conclusion is immediate, so we assume that $M>0$. Set
\[
 T=(\ddc v)^{m-1}\wedge\beta^{n-m},
\]
we then have $\nu=T\wedge\beta$. Choose open sets $B\Subset V_0\Subset\cdots\Subset V_n\Subset W\Subset D$
and fix $R\in(0,1)$ such that
$(n+1)R<\operatorname{dist}(\overline W,\partial D)$.
Let $\Delta_s:=\{\eta\in\mathbb C:|\eta|<s\}$ so that $\Delta_s^n$ is a polydisk and take $0<r<R/4$.

For $|h|\le(n+1)R$, we set
\[
 F(h)=\int_B U(x+h)f(x)\,dV(x).
\]
Choose a cutoff function $0\leq\chi\in C_c^\infty(D)$ such that $\chi$ equals $1$ on a neighborhood of $\{\overline B+h,|h|\leq(n+1)R\}$. Since $\Delta u\ge0$ and $0\le f\le Q$, we can write
\begin{align*}
 -\Delta_h F(h)
 &=\int_B \Delta u(x+h)f(x)\,dV(x)\\
 &\le Q\int_D\chi\,\Delta u\,dV
 =Q\int_Du\,\Delta\chi\,dV
 \le CQ\int_D U\,dV.
\end{align*}
Thus $F(h)+CQ|h|^2\int_D U\,dV$ is subharmonic for every large uniform constant $C$ and hence the submean value inequality yields
\begin{equation}\label{eq:translation-submean}
 F(0)\le \frac{C}{r^{2n}}\int_{\Delta_r^n}F(h)\,dV(h)
             +CQr^2\int_D U\,dV.
\end{equation}
For $h\in\Delta_r^n$, we apply Lemma~\ref{lem:cutoff} on
$\overline B\Subset V_0\Subset W$ with $w=u(\cdot+h)$ and with
$v$ to get
$\ddc v\wedge T=f\,dV$, this gives
\[
 F(h)=\int_B U(x+h)f(x)\,dV(x)=\int_B U(x+h)H_m(v)\le CM\int_{V_0} U(x+h)\,d\nu(x).
\]

We now use an induction argument to enlarge the disc in a single coordinate at each step. Namely, we prove the following claim:

\smallskip
\textbf{Claim.} For $0\le j<n$, a coordinate unit vector $e$, and
$a\in\mathbb C^n$ with $|a|\le nR$, we have
\begin{align}
 &\int_{V_j}\int_{\Delta_r}
       U(x+a+\eta e)\,\frac{dA(\eta)}{r^2}\,d\nu(x)
 \nonumber\\
 &\qquad\le C\log(1+R^2/r^2)
       \int_{V_{j+1}}\int_{\Delta_R}
       U(x+a+\eta e)\,dA(\eta)\,d\nu(x),
 \label{eq:one-disc}
\end{align}
where $dA$ is Lebesgue area measure on $\mathbb C$.

\smallskip
\noindent\textbf{Proof of the claim.}
Take $e=(0,\ldots,0,1)$ and write $x=(z',s)$, where $s$ represents the coordinate for $e$. So we can write $x+a+\eta e=(z^\prime,s+\eta)+a$. For fixed $x$, the
change of variable $t=s+\eta$ gives
\[
 \int_{\Delta_r}U((z',s+\eta)+a)\,dA(\eta)
 =\int_{|t-s|<r}U((z',t)+a)\,dA(t).
\]
On the open set $\mathcal{W}:=\{(x,t)=(z^\prime,s,t):x\in W,\ |t-s|<R\}\subset\mathbb{C}^{n+1}$, set
\[
 w(z',s,t)=u((z',t)+a),\qquad \widetilde v(z',s,t)=v(z',s).
\]
It is clear that $(z',t)+a\in D$ and hence $w$ is well-defined. In the coordinates $(z',s,t)\in \mathbb{C}^{n+1}$,
the Euclidean form is $\Omega=\beta+\beta_t$, where $\beta_t=i\,dt\wedge d\bar t$. From the definition, it is also easy to see that $w$ and $\widetilde v$ are both $m$-subharmonic with respect to $\Omega$ on $\mathcal{W}$.

Regard $T$ and $\nu$ as forms in the $x$ variables. Since
$\beta_t^2=0$, $T\wedge\beta=\nu$, and $\beta\wedge\nu=0$, Now, we define $S:=(\ddc\widetilde v)^{m-1}\wedge\Omega^{n+1-m}$, which is a closed positive current on $\mathcal{W}$. An easy computation using $\beta_t^2=0$ yields
\begin{equation}\label{eq:S}
\begin{aligned}
 S&=(\ddc\widetilde v)^{m-1}\wedge(\beta+\beta_t)^{n-m+1}
   =\nu+(n+1-m)T\wedge\beta_t,\\
 \Omega\wedge S&=(n+2-m)\nu\wedge\beta_t.
\end{aligned}
\end{equation}
Take an auxiliary plurisubharmonic function
\[
 b:=\log\frac{r^2+|t-s|^2}{r^2+R^2}.
\]
On $|t-s|<R$ we have $-\log(1+R^2/r^2)\le b\le0$. Using \eqref{eq:S}, we can write
\begin{equation}\label{eq:ddc-b-wedge-S}
\begin{aligned}
 \ddc b\wedge S
 &=\frac{r^2}{(r^2+|t-s|^2)^2}\,
      i(dt-ds)\wedge(d\bar t-d\bar s)\wedge S\\
 &=\frac{r^2}{(r^2+|t-s|^2)^2}
     \bigl(\nu+(n+1-m)T\wedge i\,ds\wedge d\bar s\bigr)
        \wedge\beta_t\\
 &\ge \frac{1}{4r^2}\,\nu\wedge\beta_t
      \qquad\text{on } |t-s|<r.
\end{aligned}
\end{equation}
Now, we apply Lemma~\ref{lem:cutoff} to $w,\widetilde v,b$ with the compact set
$\{(x,t):x\in\overline V_j,\ |t-s|\le R/4\}$ and its open neighborhood
$\{(x,t):x\in V_{j+1},\ |t-s|<R/2\}$ in $\mathbb{C}^{n+1}$. Since $(-w)\,\ddc b\wedge S\ge0$, we have
\begin{align*}
 \frac{1}{4r^2}
 \int_{\{x\in V_j,\ |t-s|<r\}}(-w)\,\nu\wedge\beta_t
 &\overset{\eqref{eq:ddc-b-wedge-S}}{\le}
   \int_{\{x\in V_j,\ |t-s|<r\}}(-w)\,\ddc b\wedge S\\
 &\le
   \int_{\{x\in\overline V_j,\ |t-s|\le R/4\}}(-w)\,\ddc b\wedge S\\
&\overset{\text{Lemma~\ref{lem:cutoff}}}{\le}
   C\log(1+R^2/r^2)
   \int_{\{x\in V_{j+1},\ |t-s|<R/2\}}(-w)\,\Omega\wedge S\\
 &\overset{\eqref{eq:S}}{=}
   C(n+2-m)\log(1+R^2/r^2)
   \int_{\{x\in V_{j+1},\ |t-s|<R/2\}}(-w)\,\nu\wedge\beta_t .
\end{align*}
Since $\nu\wedge\beta_t=2\,d\nu(x)\,dA(t)$ on $\mathbb{C}^{n+1}$, the
preceding estimates give
\begin{align*}
 &\int_{V_j}\int_{\Delta_r}
     U(x+a+\eta e)\,\frac{dA(\eta)}{r^2}\,d\nu(x)\\
 &\qquad=\frac{1}{2r^2}
     \int_{\{x\in V_j,\ |t-s|<r\}}(-w(z^\prime,s,t))\,\nu\wedge\beta_t\\
 &\qquad\le 2C(n+2-m)\log(1+R^2/r^2)
     \int_{\{x\in V_{j+1},\ |t-s|<R/2\}}(-w(z^\prime,s,t))\,\nu\wedge\beta_t\\
 &\qquad=4C(n+2-m)\log(1+R^2/r^2)
     \int_{V_{j+1}}\int_{\Delta_{R/2}}
       U(x+a+\eta e)\,dA(\eta)\,d\nu(x)\\
 &\qquad\le 4C(n+2-m)\log(1+R^2/r^2)
     \int_{V_{j+1}}\int_{\Delta_R}
       U(x+a+\eta e)\,dA(\eta)\,d\nu(x).
\end{align*}
This proves \eqref{eq:one-disc} for $e=(0,0,...,1)$. A permutation of the
coordinates gives the estimate for every coordinate unit vector $e$, and hence the proof of the claim is concluded.

We finally apply \eqref{eq:one-disc} successively to $h_1,\ldots,h_n$, starting from the integral on $V_0$. At the $j$-th step, we keep all $h_k$ with $k\ne j$ fixed and take $a=\sum_{k\ne j}h_ke_k$. Each
$|h_k|\leq R$, so $|a|\le nR$. We can then use Fubini's theorem to write
\enlargethispage{2\baselineskip}
\begin{align}
 \frac{1}{r^{2n}}\int_{\Delta_r^n}F(h)\,dV(h)
 &\le CM\int_{V_0}\int_{\Delta_r^n}
       U(x+h)\prod_{k=1}^n\frac{dA(h_k)}{r^2}\,d\nu(x)
       \notag\\*
 &\le CM\bigl(\log(1+R^2/r^2)\bigr)^n
       \int_{V_n}\int_{\Delta_R^n}U(x+h)\,dV(h)\,d\nu(x)
       \label{eq:final-Fh}\\*
 &\le CM\bigl(\log(1+R^2/r^2)\bigr)^n
       \nu(D)\int_D U\,dV,
       \notag
\end{align}
where the last inequality follows from the inclusion $V_n+\Delta_R^n\subset D$. Substituting \eqref{eq:final-Fh} into \eqref{eq:translation-submean}, we obtain
\[
 \int_B U f\,dV
 \le C\left[
 M\bigl(\log(1+R^2/r^2)\bigr)^n\nu(D)+Qr^2
 \right]\int_D U\,dV.
\]
We now take $r=R/(8\sqrt{1+Q})$ so that $Qr^2\le R^2/64$ and $\log(1+R^2/r^2)\le C(1+\log(1+Q))$, which completes the proof of \eqref{eq:flat-trace}.
\end{proof}

\section{Local integrability in the Euclidean case}

\begin{theorem}[$=$ Theorem~\ref{thm:flat}]\label{thm:flat-body}
Let $2\le m<n$,  $0<p<P_{m,n}$, and let $B\Subset D$ be bounded Euclidean
balls in $\C^n$.  Write $\beta=\ddc |z|^2$ and let $dV$ be Lebesgue measure.
Then there is a constant $C=C(n,m,p,B,D)$ such that
\begin{equation}\label{eq:flat}
 \left(\int_B |u|^p\,dV\right)^{1/p}\le C\int_D |u|\,dV
\end{equation}
for every nonpositive $u\in\SH_m(D,\beta)\cap L^1(D)$. In particular,
every $m$-subharmonic function belongs to $L^p_{\rm loc}$ for $0<p<P_{m,n}$ and the constant $P_{m,n}$ is optimal.
\end{theorem}

\begin{proof}
We first prove \eqref{eq:flat} for smooth $u$. We write $U=-u$. It is clear that we can assume without loss of generality that $\int_D U\,dV=1$.

\smallskip
\noindent\textit{1. Reduction to the estimate of sublevel sets.}
Fix $p<s<P_{m,n}$ and write $E_t:=B\cap\{u<-t\}$ for each $t>0$. By Fubini's theorem, we have
\[
 \int_B U^p\,dV=p\int_0^\infty t^{p-1}|E_t|\,dt .
\]
Since $s>p$ and $|E_t|\le |B|$, it suffices to prove that
$|E_t|\le Ct^{-s}$ for large $t$. Write $a=|E_t|$, it is clear that we may assume $a>0$. It remains to show that
\[
                           t\le C a^{-1/s},\qquad\text{for $t$ large}.
\]
Since $\int_D U\,dV=1$, we have $ta\le\int_{E_t}U\,dV\le1$. In particular, $0<a\le1$ for $t\ge1$.

\smallskip
\noindent\textit{2. An auxiliary Hessian equation.}
Choose $0\le\psi\le1$ in $C_c^\infty(E_t)$ with
$\int_{E_t}\psi\,dV\ge a/2$, which is possible because $E_t$ is open. Set
$f:=1+a^{-1}\psi$. Then, we can use $\int_{E_t}\psi\,dV\ge a/2$ to write
\[
 \int_B U f\,dV\ge a^{-1}\int_{E_t}U\psi\,dV\ge t/2 .
\]
It now suffices to bound $\int_B U f\,dV$ by $Ca^{-1/s}$.

Let $v\in\SH_m(\overline{D},\beta)\cap C^\infty(\overline{D})$ be the solution of the following Dirichlet problem (cf. \cite{Li})
\[
 \begin{cases}
  H_m(v)=f\,dV & \text{in } D,\\
  v=0         & \text{on } \partial D.
 \end{cases}
\]
We now fix $q>n/m$ such that $(1-1/q)/m<1/s$, which can be done because $s<P_{m,n}$. Since $0\le\psi\le1$ and $\psi$ is supported in $E_t$, we have
\[
 \int_D\psi^q\,dV\le\int_D\psi\,dV\le |E_t|=a.
\]
In particular,
\[
 \int_D f\,dV=|D|+\frac{1}{a}\int_D\psi\,dV\le |D|+1.
\]
Now, we can compute that
\begin{align*}
 \|f\|_{L^q(D)}
 &\le \|1\|_{L^q(D)}+a^{-1}\|\psi\|_{L^q(D)}\\
 &\le |D|^{1/q}+a^{-1}a^{1/q}\\
 &\le \bigl(|D|^{1/q}+1\bigr)a^{-(1-1/q)},
\end{align*}
where the last inequality uses $0<a\le1$. Put $T=(\ddc v)^{m-1}\wedge\beta^{n-m}$ and $\nu=T\wedge\beta=H_{m-1}(v)$.
Applying \eqref{eq:dirichlet-sup} and \eqref{eq:dirichlet-mass} with
$j=m-1$, we get
\begin{equation}\label{eq:test-bound}
 \|v\|_{L^\infty(D)}\le C_q a^{-\frac{(1-1/q)}{m}},\qquad \nu(D)\le C .
\end{equation}

\noindent\textit{3. Conclusion.}
For $t\ge1$ we have $0<a\le1$. Since $\|f\|_{L^\infty(D)}\le1+a^{-1}$,
\[
 1+\log(1+\|f\|_{L^\infty(D)})\le C(1+|\log a|).
\]
Using Proposition~\ref{prop:trace}, \eqref{eq:test-bound}, and the
normalization $\int_D U\,dV=1$, we obtain
\[
 \frac t2\le\int_B U f\,dV
 \le C\left[1+ \|v\|_{L^\infty(D)}\nu(D)
       \bigl(1+\log(1+\|f\|_{L^\infty(D)})\bigr)^n\right]
 \le C a^{-\frac{(1-1/q)}{m}}(1+|\log a|)^n .
\]
Since $(1-1/q)/m<1/s$, we have for $0<a\le1$,
\[
 a^{-(1-1/q)/m}(1+|\log a|)^n
 =a^{-1/s}
   \left[a^{1/s-(1-1/q)/m}(1+|\log a|)^n\right]
 \le C a^{-1/s}.
\]
It follows that $t\le C a^{-1/s}$ and the proof of the case where $u$ is smooth is finished.

For a general $u\in\SH_m(D,\beta)\cap L^1(D)$ with $u\leq0$, fix a coordinate ball
$B\Subset D'\Subset D$. For $0<\varepsilon<\operatorname{dist}(D',\partial D)$, the regularization
$u_\varepsilon=u*\rho_\varepsilon$ is smooth and $m$-subharmonic on $D'$ by \cite[Proposition~3.1(iv)]{Blo}, while Fubini's theorem yields that
$\int_{D'}|u_\varepsilon|\,dV\le\int_D|u|\,dV$. Since $u_\varepsilon\to u$ almost everywhere on $D'$, Fatou's lemma
and the estimate for $u_{\varepsilon}$ on $B\Subset D'$ give
\begin{align*}
 \left(\int_B |u|^p\,dV\right)^{1/p}
 &\le \liminf_{\varepsilon\downarrow0}
      \left(\int_B |u_\varepsilon|^p\,dV\right)^{1/p}\\
 &\le C\liminf_{\varepsilon\downarrow0}\int_{D'}|u_\varepsilon|\,dV
 \le C\int_D |u|\,dV.
\end{align*}
This proves \eqref{eq:flat}. 

Finally, it was observed by B{\l}ocki \cite{Blo} that $G_m(z):=-|z|^{-2(n-m)/m}$
is $m$-subharmonic. At $p=P_{m,n}$ one has
$|G_m(z)|^{P_{m,n}}=|z|^{-2n}$, which is not integrable near $0$. Consequently, the exponent $P_{m,n}$ is optimal and the proof is finally concluded.
\end{proof}

\section{Passage to a general Hermitian metric}\label{sec:variable}

We prove Theorem~\ref{thm:metric} using an approximation argument. Let
$u\in\SH_m(W,\omega)\cap L^1(W,\omega^n)$ be such that $u\leq0$. Our goal is to establish the following estimate:
\[
 \left(\int_K|u|^p\,\omega^n\right)^{1/p}\le C_K\int_W|u|\,\omega^n .
\]
Fix $1<p<P_{m,n}$ and set $u_k=\max\{u,-k\}$ for $k\ge1$. By choosing a finite
covering of $K$ and using the monotone convergence theorem, it suffices to prove, on
sufficiently small coordinate balls $4B_0\Subset W$,
\[
 \left(\frac{1}{|B_0|}\int_{B_0}|u_k|^p\,dV\right)^{1/p}
       \le \frac{C}{|4B_0|}\int_{4B_0}|u_k|\,dV
       \qquad \text{for every } k\ge1
\]
with the uniform constant $C$ independent of $k$. Here if we write $B=B(c,r)$, then $aB:=B(c,ar)$ is the concentric ball and $|B|:=\int_BdV$ is the Euclidean volume of $B$. We need the following basic estimate:

\begin{theorem}[{\cite[Theorem~2.1]{Shen}}]
\label{thm:shen-local}
Let $1<p<q<\infty$ and $N>1$ be fixed constants. There exist $\eta_0=\eta_0(n,p,q,N)>0$ and
$C=C(n,p,q,N)>0$ with the following property.
Let $B_0\subset\mathbb R^n$ be a ball, $F\in L^p(4B_0)$, and
$0\le\eta\le\eta_0$. Suppose that for every ball $B\subset 2B_0$
with $100r_B\le r_{B_0}$, there exist measurable functions $F_B,R_B$
on $2B$ satisfying $|F|\le |F_B|+|R_B|$ on $2B$ and
\[
 \begin{aligned}
 \frac{1}{|2B|}\int_{2B}|F_B|\,dV
       &\le \frac{\eta}{|100B|}\int_{100B}|F|\,dV,\\
 \left(\frac{1}{|2B|}\int_{2B}|R_B|^q\,dV\right)^{1/q}
       &\le \frac{N}{|100B|}\int_{100B}|F|\,dV .
 \end{aligned}
\]
Then
\[
 \left(\frac{1}{|B_0|}\int_{B_0}|F|^p\,dV\right)^{1/p}
       \le \frac{C}{|4B_0|}\int_{4B_0}|F|\,dV .
\]
\end{theorem}

We write $\|A\|_{\mathrm{op}}:=\sup_{|\xi|=1}|A\xi|$ to be the operator norm
of a matrix $A$ with respect to the standard Euclidean norm on $\mathbb C^n$.

The following lemma justifies the conditions of Theorem~\ref{thm:shen-local} for $u$ (with $F_B:=u-v$ and $R_B:=v$) when $\omega$ is sufficiently close to $\beta$. In applications, we would set $u_k:=\max(u,-k)$ to achieve the $L^p$ condition in Theorem~\ref{thm:shen-local} and then let $k\to\infty$.

\begin{lemma}\label{lem:metric-approx}
For every $\eta>0$ there exists $\kappa=\kappa(n,m,\eta)>0$ with the
following property. Let $\omega$ be a Hermitian form on $100B\subset\mathbb{C}^n$ such that its Hermitian matrix $G$ satisfies $\sup_{100B}\|G-I\|_{\mathrm{op}}\le\kappa$.
For every $u\in\SH_m(100B,\omega)\cap L^1(100B)$ with $u\leq0$, one can
find $v\in\SH_m(100B,\beta),v\leq0$ such that
$\frac{1}{|100B|}\int_{100B}|v|\,dV\le\frac{1}{|100B|}\int_{100B}|u|\,dV$ and, for every $1<q<P_{m,n}$,
\begin{equation}\label{eq:metric-approx}
 \begin{aligned}
 \frac{1}{|2B|}\int_{2B}|u-v|\,dV
       &\le \frac{\eta}{|100B|}\int_{100B}|u|\,dV,\\
 \left(\frac{1}{|2B|}\int_{2B}|v|^q\,dV\right)^{1/q}
       &\le \frac{C_{n,m,q}}{|100B|}\int_{100B}|u|\,dV.
 \end{aligned}
\end{equation}
\end{lemma}

\begin{proof}
Write $D_r=B(0,r)$. We can assume without loss of generality that $B=D_1$ and $\frac{1}{|100B|}\int_{100B}|u|\,dV=1$. Indeed, let $B=B(c,r)$ and $M:=\frac{1}{|100B|}\int_{100B}|u|\,dV$.
If $M=0$, we can take $v=0$. If $M>0$, set
\[
 \Phi(z):=c+rz,\qquad \widetilde u:=M^{-1}u\circ \Phi,\qquad
 \widetilde\omega:=r^{-2}\Phi^*\omega.
\]
By the standard change of variables, it is easy to see that the coefficient matrix of $\widetilde\omega$ is $G\circ\Phi$, $\widetilde u\in\SH_m(D_{100},\widetilde\omega)$, and $\frac{1}{|D_{100}|}\int_{D_{100}}|\widetilde u|\,dV=1$. If we have constructed $\widetilde v$ satisfying $\frac{1}{|D_{100}|}\int_{D_{100}}|\widetilde v|\,dV\le\frac{1}{|D_{100}|}\int_{D_{100}}|\widetilde u|\,dV$ and \eqref{eq:metric-approx} on $D_{100}$, then
$v:=M\widetilde v\circ \Phi^{-1}$ is the desired function on $100B$. We need the following claim:

\textbf{Claim.} Suppose $\omega_j$ are Hermitian forms on $D_{100}$ with matrices $G_j\to I$ uniformly on $D_{100}$ and that
\begin{equation}\label{eq:normalization-of-uj}
     u_j\in\SH_m(D_{100},\omega_j),\qquad u_j\le0,\qquad
 \frac{1}{|D_{100}|}\int_{D_{100}}|u_j|\,dV=1.
\end{equation}
Then after passing to a subsequence, there exists
$v\in\SH_m(D_{100},\beta)$ such that
\[
 u_j\longrightarrow v\ \text{in }L^1(D_2),\qquad v\le0,\qquad
 \frac{1}{|D_{100}|}\int_{D_{100}}|v|\,dV\le1.
\]

\smallskip
We first show that the claim directly yields the construction of $v$. If the conclusion failed for some fixed $\eta>0$ and arbitrarily small $\kappa$, there would exist $u_j$ satisfying \eqref{eq:normalization-of-uj},
with $\sup_{D_{100}}\|G_j-I\|_{\mathrm{op}}\le1/j$, and such that
\[
 \begin{gathered}
 \frac{1}{|D_2|}\int_{D_2}|u_j-v|\,dV>\eta\\
 \text{for every }v\in\SH_m(D_{100},\beta)
 \text{ with }v\le0,\quad \frac{1}{|D_{100}|}\int_{D_{100}}|v|\,dV\le1.
 \end{gathered}
\]
This contradicts the claim because we would have $u_j\to v$ in $L^1(D_2)$. Consequently, the first inequality in \eqref{eq:metric-approx} holds and the second follows from Theorem~\ref{thm:flat}, which completes the proof.

\smallskip
\textbf{Proof of the claim.}
We first show that $u_j$ is subharmonic when $j$ is large enough, which amounts to prove
$\ddc u_j\wedge\beta^{n-1}\ge0$. Since $u_j\in\SH_m(D_{100},\omega_j)$, it suffices to construct a positive real $(1,1)$-form $\gamma_j>0$ such that $\gamma_j\wedge\omega_j^{n-2}=\beta^{n-1}$. We set $\gamma_j:=\omega_j+\eta_j$ for some $\eta_j$ to be assigned, it reduces the construction of $\gamma_j$ to solve the following system of linear equations: 
\begin{equation}\tag{*}\label{eq:metric-approx-correction}
 \eta_j\wedge\omega_j^{n-2}=\beta^{n-1}-\omega_j^{n-1}.
\end{equation}
In a fixed coordinate chart, the system of linear equations can be written as 
$$
A_j(z)x_j(z)=B_j(z),
$$
where $A_j(z)$ is the $n^2\times n^2$ matrix of the linear map
$\alpha\mapsto\alpha\wedge\omega_j(z)^{n-2}$ (under some fixed basis), and
$x_j(z)$ and $B_j(z)$ are the coefficient vectors of $\eta_j(z)$
and $\beta^{n-1}-\omega_j(z)^{n-1}$, respectively. We write $\beta=\omega_\infty$.
At $\omega_\infty$, the matrix $A_\infty$ is invertible.
Indeed, we have $\eta_\infty\wedge\beta^{n-2}=0$, which gives
 $\sigma_1(\eta_\infty[\lambda])=\sigma_2(\eta_\infty[\lambda])=0$ after wedging with $\beta$ and $\eta_\infty$. Consequently, we have
\[
 \sum_i\lambda_i^2=\sigma_1(\eta_\infty[\lambda])^2-2\sigma_2(\eta_\infty[\lambda])=0,
\]
and thus $\eta_\infty=0$. This means that $A_\infty(z)x_\infty(z)=B_\infty(z)$ has only zero solutions and hence $A_\infty$ is invertible.

Since $\omega_j\to\beta$ uniformly, it is clear that $A_j\to A_\infty$ uniformly, which also implies that $A_j$ is invertible and thus \eqref{eq:metric-approx-correction} is solvable for large $j$. Furthermore, we have the estimate
\[
 \|\eta_j\|_{C^0}\le
 C\|\beta^{n-1}-\omega_j^{n-1}\|_{C^0}\longrightarrow0.
\]
Thus $\gamma_j=\omega_j+\eta_j\to\beta$ uniformly.
In particular, $\gamma_j$ is positive definite for large $j$ and hence $u_j$ are subharmonic for $j$
 large. 
 
 By standard weak compactness of subharmonic functions, after passing to a subsequence, we have $u_j\to v$ in $L^1_{\mathrm{loc}}(D_{100})$ with $v$ subharmonic and $v\le0$. Since $D_2\Subset D_{100}$, using Fatou's lemma we can write
\[
 \lim_{j\to\infty}\frac{1}{|D_2|}\int_{D_2}|u_j-v|\,dV=0,\qquad
 \frac{1}{|D_{100}|}\int_{D_{100}}|v|\,dV
   \le\liminf_{j\to\infty}\frac{1}{|D_{100}|}\int_{D_{100}}|u_j|\,dV=1.
\]
It remains to show that $v$ is actually $m$-subharmonic.

\smallskip
Fix smooth forms $\alpha_1,\ldots,\alpha_{m-1}\in\Gamma_m(\beta)$ on $D_{100}$
and $0\le\chi\in C_c^\infty(D_{100})$.
Set $T:=\alpha_1\wedge\cdots\wedge\alpha_{m-1}$ and fix a relatively compact
neighborhood $E\Subset D_{100}$ of $\operatorname{supp}\chi$. We have to show that
$\int_{D_{100}}\chi dd^cv\wedge T\wedge\beta^{n-m}=\langle\ddc v,\chi T\wedge\beta^{n-m}\rangle\ge0$. The basic idea is to take the limit in $ \langle\ddc u_j,\chi T\wedge\omega_j^{n-m}\rangle\geq0$.

Since $\omega_j\to\beta$ uniformly and $\alpha_\ell\in\Gamma_m(\beta)$ on $D_{100}$, we obtain easily that $\alpha_\ell\in\Gamma_m(\omega_j)$ on $E$ for all large
$j$. Consequently, we have
\[
 \langle\ddc u_j,\chi T\wedge\omega_j^{n-m}\rangle\geq0,
\]
for all sufficiently large $j$. Let $\xi_j$ be the smooth real $(1,1)$-form determined by
\[
 \xi_j\wedge\omega_j^{n-2}
 =T\wedge(\beta^{n-m}-\omega_j^{n-m}).
\]
the existence of $\xi_j$ follows from similar arguments as above, and we also have $\|\xi_j\|_{C^0(E)}\to0$. Fix $\varepsilon>0$. As
$\gamma_j\to\beta$ uniformly, the form $\xi_j+\varepsilon\gamma_j$
is positive definite on $E$ for all sufficiently large $j$. Since $u_j\in\SH_m(D_{100},\omega_j)$, we can write
\[
 \begin{aligned}
 0
 &\le \langle\ddc u_j,
        \chi(\xi_j+\varepsilon\gamma_j)\wedge\omega_j^{n-2}\rangle\\
 &=\langle\ddc u_j,\chi T\wedge(\beta^{n-m}-\omega_j^{n-m})\rangle
   +\varepsilon\int_{D_{100}}u_j\,\ddc\chi\wedge\beta^{n-1}.
 \end{aligned}
\]
Thanks to \eqref{eq:normalization-of-uj}, the integral $\int_{D_{100}}u_j\,\ddc\chi\wedge\beta^{n-1}$ is bounded uniformly in $j$. This combined with $\langle\ddc u_j,\chi T\wedge\omega_j^{n-m}\rangle\ge0$ yields that
\[
 \langle\ddc u_j,\chi T\wedge\beta^{n-m}\rangle\ge-C\varepsilon.
\]
Letting $j\to\infty$ and using the convergence $u_j\to v$ in $L^1_{\mathrm{loc}}(D_{100})$, we deduce that 
$\langle\ddc v,\chi T\wedge\beta^{n-m}\rangle\ge-C\varepsilon$.
Since $\varepsilon>0$ is arbitrary, we get $v\in\SH_m(D_{100},\beta)$, which completes the proof of the claim.
\end{proof}

\begin{theorem}[$=$ Theorem~\ref{thm:metric}]\label{thm:metric-body}
Let $(X,\omega)$ be a Hermitian manifold of dimension $n$ and let $\chi$
be a smooth real $(1,1)$-form on $X$. Set $dV=\omega^n$.  Suppose that $2\le m<n$, $0<p<P_{m,n}$,
and $K$ is a compact subset of an open set $W\subset X$. Then there is a
constant $C=C(K,W,\chi,\omega,m,p)$ such that
\[
 \left(\int_K |u|^pdV\right)^{1/p}
     \le C\left(1+\int_W |u|dV\right)
\]
for every $u\in\SH_m(W,\chi,\omega)\cap L^1(W,\omega^n)$ with $u\le0$.
When $\chi=0$, the estimate holds with just $C\int_W |u|dV$
on the right-hand side. In particular, every $(\chi,\omega,m)$-subharmonic function
belongs to $L^p_{\mathrm{loc}}$ for $0<p<P_{m,n}$.
\end{theorem}

\begin{proof}
We first assume that $p>1$ and fix some constants $1<p<q<P_{m,n}$. Take $N=C_{n,m,q}$ in
Theorem~\ref{thm:shen-local}, and set
\[
 \eta=\tfrac12\eta_0(n,p,q,C_{n,m,q}),\qquad
 \kappa=\kappa(n,m,\eta)
\]
as in Lemma~\ref{lem:metric-approx}. For a fixed point $x\in W$, choose a holomorphic
coordinate chart $x\in U\Subset W$ with $\omega(x)=\beta$. By continuity there is a ball $B_0$
centered at $x$ with $4B_0\Subset U\Subset W$,
and such that $\sup_{4B_0}\|G-I\|_{\mathrm{op}}\le\kappa$. For a small ball $B\subset2B_0$
with $100r_B\le r_{B_0}$, we have $100B\subset3B_0$. Therefore, we also have $\sup_{100B}\|G-I\|_{\mathrm{op}}\le\kappa$.

Set $u_k:=\max\{u,-k\}$, which belongs to $\SH_m(W,\omega)\cap L_{\mathrm{loc}}^\infty(W)$
by \cite[Proposition~2.6(b)]{GN}. Apply Lemma~\ref{lem:metric-approx}
on $100B$ to $u_k$, we get a function $v_{k}\in\SH_m(100B,\beta)$ such that
\[
        F=u_k\quad\text{on }4B_0,\qquad     F_B=u_k-v_{k},\qquad R_B=v_{k}\quad\text{on }2B 
\]
satisfy the hypothesis of Theorem~\ref{thm:shen-local} with uniform constants $\eta$ and $C$ for all $B$ and $k$. We can then deduce that
\[
 \left(\frac{1}{|B_0|}\int_{B_0}|u_k|^p\,dV\right)^{1/p}
 \le \frac{C}{|4B_0|}\int_{4B_0}|u_k|\,dV\le \frac{C}{|4B_0|}\int_{4B_0}|u|\,dV ,
\]
where $C$ depends only on $n,m,p,q$. Letting $k\to\infty$ we obtain
\begin{equation}\label{eq:metric-local}
 \left(\frac{1}{|B_0|}\int_{B_0}|u|^p\,dV\right)^{1/p}
   \le \frac{C}{|4B_0|}\int_{4B_0}|u|\,dV .
\end{equation}
Now, we choose finitely many such balls $B_i$ covering $K$ and constants
$0<a_i\le b_i$ with $a_i\,dV\le\omega^n\le b_i\,dV$ on $4B_i$.
By \eqref{eq:metric-local}, we can write
\[
 \int_K |u|^p\,\omega^n
 \le\sum_i b_i|B_i|
        \left(\frac{C}{a_i|4B_i|}\int_{4B_i}|u|\,\omega^n\right)^p
 \le C_K^p\left(\int_W|u|\,\omega^n\right)^p .
\]
For $0<p\le1$, set $V_K=\int_K\omega^n$ and clearly we can assume that $V_K>0$. For $0<p\le1$ and $V_K>0$, For the concave function $t\mapsto t^p$ and the probability measure $\omega^n/V_K$ on $K$, we use Jensen's inequality to derive 
\[
 \frac{1}{V_K}\int_K |u|^p\,\omega^n
 \le \left(\frac{1}{V_K}\int_K |u|\,\omega^n\right)^p.
\]
Taking the $p$-th root and multiplying by $V_K^{1/p}$, we finally obtain
\[
 \left(\int_K |u|^p\,\omega^n\right)^{1/p}
 \le V_K^{1/p-1}\int_K |u|\,\omega^n.
\]
For a general $\chi$ and $p>1$, take a relatively compact coordinate ball
$U\Subset W$ and choose $\rho(z)=A|z|^2-H\le0$ on $U$, with $A\beta\ge\chi$.
Since
\[
 \ddc(u+\rho)=(\chi+\ddc u)+(A\beta-\chi),
\]
we have $u+\rho\in\SH_m(U,\omega)$ and $u+\rho\le0$. On each compact
$K'\Subset U$, the estimate for $\chi=0$ gives
\[
 \|u\|_{L^p(K',\omega^n)}
 \le C\int_U |u+\rho|\,\omega^n+\|\rho\|_{L^p(K',\omega^n)}
 \le C'\left(1+\int_U|u|\,\omega^n\right).
\]
A finite covering of $K$ gives the desired estimate. 
\end{proof}

 Theorem~\ref{thm:metric} gives the following 
 uniform integrability estimate.

\begin{corollary}\label{cor:compact-lq}
Let $(X,\omega)$ be a compact connected K\"ahler manifold of dimension
$n$, and let $1<m<n$. Given $B>0$ and $1\le q<P_{m,n}$, there exists
$C_q=C_q(X,\omega,m,B,q)$ such that
\begin{equation}\label{eq:lq}
 \int_X|u-\sup_Xu|^q\,dV\le C_q
\end{equation}
for every smooth closed real $(1,1)$-form $\chi\le B\omega$ and every
$u\in\SH_m(X,\chi,\omega)$.
\end{corollary}
\begin{proof}
Set $v=u-\sup_Xu$. Since $\chi\le B\omega$, we have that
$v\in\SH_m(X,B\omega,\omega)$ and $v\le0$. Applying
Theorem~\ref{thm:metric} with $K=W=X$ and background $B\omega$, we obtain that
\[
 \|v\|_{L^q(X,dV)}
   \le C(X,\omega,m,B,q)\bigl(1+\|v\|_{L^1(X,dV)}\bigr),
\]
 then  \eqref{eq:lq} follows from  \eqref{eq:lone} below.
\end{proof}

\section{Volume--capacity estimate and complex Hessian equations}\label{sec:applications}
In this section,  let $(X,\omega)$ be a compact connected K\"ahler manifold of complex dimension $n$ and let $\chi$ be a smooth closed real $(1,1)$-form on $X$. Suppose that $\SH_m(X,\chi,\omega)\ne\varnothing$. We also write $M=M_{\chi}:=\int_X H_{\chi,m}(V)$ and $V=V_{\chi,m}:=\big(\sup\{v\in\SH_m(X,\chi,\omega):v\le0\}\big)^*$. We say that $[\chi]$ is \textit{$(\omega,m)$-big} if $M_\chi>0$.
\subsection{Preliminaries}
We recall the construction of non-$m$-polar Hessian products and establish their basic properties, including the monotonicity of total mass and the comparison principles used in this and subsequent sections.
\subsubsection{Non-\texorpdfstring{$m$}{m}-polar Hessian measures}\label{sec:products}
By \cite[Proposition~2.14, Lemma~2.27]{PSWZ}, we have $V\in\SH_m(X,\chi,\omega)$ and $V\le0$.
 Assume that $\chi\le B\omega$, \cite[Proposition~2.15]{PSWZ} gives
\begin{equation}\label{eq:lone}
 \int_X(\sup_Xu-u)\,dV\le C_1,\qquad u\in\SH_m(X,\chi,\omega),
\end{equation}
where $C_1=C_1(X,\omega,m,B)$.

 Set $v_L=\max(v,-L)$. For $w_1,\ldots,w_m\in\SH_m(U,\omega)$ on a coordinate ball $U$, set $O_L=\bigcap_i\{w_i>-L\}$ and define the local non-$m$-polar product as 
\begin{equation}\label{eq:trunc}
 \mathcal H(w_1,\ldots,w_m):=\lim_{L\to\infty}\one_{O_L}\,
 \ddc w_{1,L}\wedge\cdots\wedge\ddc w_{m,L}\wedge\omega^{n-m},
\end{equation}
which is a limit of positive Radon measures by
\cite[Theorem~3.3]{KN}. Write $\mathcal H(w)=\mathcal H(w,\ldots,w)$.
Thanks to the multilinearity \cite[Definition~3.4]{KN} and
symmetry \cite[Corollary~3.22]{KN}, every term
$\one_{O_L}\,\ddc w_{1,L}\wedge\cdots\wedge\ddc w_{m,L}
\wedge\omega^{n-m}$ is dominated by
$\mathcal H(\sum_{i=1}^m w_{i,L})$, which puts no mass on $m$-polar sets by \cite[Proposition~7.7]{KN}. For $L'>L$, applying
\cite[Corollary~5.2]{KN} to $w_{i,L}=\max(w_{i,L'},-L)$, we get
\[
 \one_{O_L}\mathcal H(w_{1,L'},\ldots,w_{m,L'})
 =\one_{O_L}\mathcal H(w_{1,L},\ldots,w_{m,L}).
\]
Since $O_L\subset O_{L'}$, the measures in \eqref{eq:trunc} increase
with $L$. Consequently, these non $m$-polar measures converge strongly to $\mathcal H(w_1,\ldots,w_m)$, which also puts no mass $m$-polar sets.

Similar to the proof in \cite[Lemma~2.7]{LN22} (using
\cite[Lemma~5.1, Corollary~5.2]{KN}), we have the following plurifine locality property:

\begin{lemma}\label{lem:plurifine-locality}
Let $E\subset U$ be a finite intersection of sets of the form
$\{a>b\}$ with $a,b\in\SH_m(U,\omega)$. If
$w_i,z_i\in\SH_m(U,\omega)$ and $w_i=z_i$ on $E$ for
$i=1,\ldots,m$, then
\[
 \one_E\mathcal H(w_1,\ldots,w_m)
 =\one_E\mathcal H(z_1,\ldots,z_m).
\]
\end{lemma}

Let $\chi_i$ be smooth closed real $(1,1)$-forms. On a coordinate ball  $U$,  write  $\chi_i=\ddc b_i$, then we have $u_i\in\SH_m(U,\chi_i,\omega)$ if and only if $u_i+b_i\in\SH_m(U,\omega)$. For $u_i\in\SH_m(X,\chi_i,\omega)$, the local non-m-polar products $\mathcal H(u_1+b_1,\ldots,u_m+b_m)$ is independent of the choice of $b_i$ and agree on the overlapping regions because two choices of $b_i$ differ only by a pluriharmonic function. We can then define the global non-$m$-polar product
\[
 H_{\chi,m}(u_1,\cdots, u_m):=\langle(\chi_1+\ddc u_1)\wedge\cdots\wedge(\chi_m+\ddc u_m)\rangle
       \wedge\omega^{n-m}
\]
on $X$. In the mixed product, the subscript $\chi$ stands for
$(\chi_1,\ldots,\chi_m)$. We write $H_{\chi,m}(u)$ when all the
backgrounds and all the potentials coincide.

Let $B>0$ large such that $\chi_i\le B\omega$, using Lemma~\ref{lem:plurifine-locality} on $E_L=\bigcap_i\{u_i>-L\}$, we have
\[
 H_{\chi,m}(u_1,\cdots, u_m)(E_L)\le\int_X\bigwedge_{i=1}^m(B\omega+\ddc u_{i,L})\wedge\omega^{n-m}
          =B^m\mbox{Vol}_\omega(X).
\]
Taking $L\to\infty$, we see that the measure $H_{\chi,m}(u_1,\cdots, u_m)$ is finite, since it puts no mass on $m$-polar sets. We record the following basic properties.

\begin{lemma}\label{lem:max-mixed}
Let $\chi_i$ be smooth closed real $(1,1)$-forms and let
$u_i\in\SH_m(X,\chi_i,\omega)$ for $0\le i\le m$.
Write $T_i=\chi_i+\ddc u_i$. Then the following hold.
\begin{enumerate}[(i)]
\item The non-$m$-polar product is symmetric and multilinear. More precisely, for any $a,b\ge0$,
\begin{equation}\label{eq:multilinearity}
\begin{aligned}
 &\langle(aT_0+bT_1)\wedge T_2\wedge\cdots\wedge T_m\rangle
       \wedge\omega^{n-m}\\
 &\quad=a\langle T_0\wedge T_2\wedge\cdots\wedge T_m\rangle
       \wedge\omega^{n-m}\\
 &\qquad+b\langle T_1\wedge T_2\wedge\cdots\wedge T_m\rangle
       \wedge\omega^{n-m}.
\end{aligned}
\end{equation}

\item Let $\mu$ be a positive Radon measure vanishing on $m$-polar
sets and let $f_1,\ldots,f_m$ be nonnegative measurable functions.
If
\[
 H_{\chi_i,m}(u_i)\ge f_i\,d\mu,\qquad 1\le i\le m,
\]
then
\begin{equation}\label{eq:mixed-type}
 H_{\chi,m}(u_1,\ldots,u_m)
 \ge(f_1\cdots f_m)^{1/m}\,d\mu.
\end{equation}

\item For any $u,v\in\SH_m(X,\chi,\omega)$, we have
\begin{equation}\label{eq:max}
 H_{\chi,m}(\max(u,v))
 \ge\one_{\{u\ge v\}}H_{\chi,m}(u)
    +\one_{\{u<v\}}H_{\chi,m}(v).
\end{equation}

\item Let $u,v\in\SH_m(X,\chi,\omega)$ and let $h_1,h_2$ be
nonnegative measurable functions satisfying
\[
 H_{\chi,m}(u)\ge h_1\,dV,\qquad
 H_{\chi,m}(v)\ge h_2\,dV.
\]
Then for any $0<t<1$,
\begin{equation}\label{eq:mixed}
 H_{\chi,m}((1-t)u+tv)
 \ge\big((1-t)h_1^{1/m}+th_2^{1/m}\big)^m\,dV.
\end{equation}
\end{enumerate}
\end{lemma}

\begin{proof}
On a coordinate ball $U$, write $\chi_i=\ddc b_i$ and
$w_i=u_i+b_i\in\SH_m(U,\omega)$ for $0\le i\le m$. Set
\[
 O_L=\bigcap_{i=1}^m\{w_i>-L\},\qquad
 E_L=O_L\cap\{w_0>-L\}.
\]

\smallskip
\noindent\emph{(i)}
The symmetry follows directly from \eqref{eq:trunc} and
\cite[Corollary~3.22]{KN}. To prove \eqref{eq:multilinearity}, note that
\[
 aT_0+bT_1=\ddc(aw_0+bw_1)\quad\text{on }U.
\]
By Lemma~\ref{lem:plurifine-locality} and
\cite[Definition~3.4]{KN}, we have
\[
\begin{aligned}
 &\one_{E_L}\mathcal H(aw_0+bw_1,w_2,\ldots,w_m)\\
 &\quad=\one_{E_L}\mathcal H(aw_{0,L}+bw_{1,L},
                             w_{2,L},\ldots,w_{m,L})\\
 &\quad=a\one_{E_L}\mathcal H(w_{0,L},w_{2,L},\ldots,w_{m,L})
       +b\one_{E_L}\mathcal H(w_{1,L},w_{2,L},\ldots,w_{m,L})\\
 &\quad=a\one_{E_L}\mathcal H(w_0,w_2,\ldots,w_m)
       +b\one_{E_L}\mathcal H(w_1,w_2,\ldots,w_m).
\end{aligned}
\]
Since
\[
 U\setminus\bigcup_{L=1}^\infty E_L
 =\bigcup_{i=0}^m\{w_i=-\infty\}
\]
is $m$-polar, letting $L\to\infty$ gives
\eqref{eq:multilinearity}.

\smallskip
\noindent\emph{(ii)}
By Lemma~\ref{lem:plurifine-locality}, for $1\le i\le m$,
\[
 \mathcal H(w_{i,L})
 \ge\one_{O_L}\mathcal H(w_{i,L})
 =\one_{O_L}\mathcal H(w_i)
 \ge\one_{O_L}f_i\,d\mu.
\]
Applying \cite[Theorem~3.9]{DL} to $w_{1,L},\ldots,w_{m,L}$, we obtain
\[
\begin{aligned}
 \one_{O_L}\mathcal H(w_1,\ldots,w_m)
 &=\one_{O_L}\mathcal H(w_{1,L},\ldots,w_{m,L})\\
 &\ge\one_{O_L}(f_1\cdots f_m)^{1/m}\,d\mu.
\end{aligned}
\]
Letting $L\to\infty$ gives \eqref{eq:mixed-type}, since
\[
 \mu\left(U\setminus\bigcup_{L=1}^\infty O_L\right)
 =\mu\left(\bigcup_{i=1}^m\{w_i=-\infty\}\right)=0.
\]

\smallskip
\noindent\emph{(iii)}
Write $\chi=\ddc b$ on $U$ and put $f=u+b$, $g=v+b$ and
$O_L=\{f>-L\}\cap\{g>-L\}$. By
Lemma~\ref{lem:plurifine-locality} and
\cite[Proposition~2.21]{PSWZ}, we have
\[
\begin{aligned}
 \one_{O_L}\mathcal H(\max(f,g))
 &=\one_{O_L}\mathcal H(\max(f_L,g_L))\\
 &\ge\one_{O_L}\bigl(
       \one_{\{f_L\ge g_L\}}\mathcal H(f_L)
      +\one_{\{f_L<g_L\}}\mathcal H(g_L)\bigr)\\
 &=\one_{O_L}\bigl(
       \one_{\{f\ge g\}}\mathcal H(f)
      +\one_{\{f<g\}}\mathcal H(g)\bigr).
\end{aligned}
\]
Letting $L\to\infty$ gives \eqref{eq:max}.

\smallskip
\noindent\emph{(iv)}
By \eqref{eq:multilinearity} and \eqref{eq:mixed-type} with
$\mu=dV$, we obtain
\[
\begin{aligned}
 &H_{\chi,m}((1-t)u+tv)\\
 &\quad=\sum_{k=0}^m\binom{m}{k}(1-t)^kt^{m-k}
 H_{\chi,m}(\underbrace{u,\ldots,u}_{k},
             \underbrace{v,\ldots,v}_{m-k})\\
 &\quad\ge\sum_{k=0}^m\binom{m}{k}(1-t)^kt^{m-k}
             h_1^{k/m}h_2^{(m-k)/m}\,dV\\
 &\quad=\big((1-t)h_1^{1/m}+th_2^{1/m}\big)^m\,dV.
\end{aligned}
\]
\end{proof}

The non-$m$-polar products are indeed closed positive currents, which was already obtained by Fu--Li--Zhang--Zhang \cite{FLZZ26b}, we give a proof for the reader's convenience.

\begin{lemma}[cf.~{\cite[Section~4.2]{FLZZ26b}}]
\label{lem:hessian-product-closed}
Let $1\le k\le m$. For $1\le i\le k$, let $\chi_i$ be a smooth
closed real $(1,1)$-form on $X$ and
$u_i\in\SH_m(X,\chi_i,\omega)$. Then
\[
 \left\langle\bigwedge_{i=1}^k(\chi_i+\ddc u_i)\right\rangle
 \wedge\omega^{n-m}
\]
is a closed positive current of bidegree $(n-m+k,n-m+k)$.
\end{lemma}

\begin{proof}
The case $k=m$ is clear. For $k<m$, locally write $\chi_i=\ddc b_i$,
$w_i=u_i+b_i$ and $O_L=\bigcap_{i=1}^k\{w_i>-L\}$. The product $ \left\langle\bigwedge_{i=1}^k(\chi_i+\ddc u_i)\right\rangle
 \wedge\omega^{n-m}$ is locally defined to be
\[
 \langle T_1\wedge\cdots\wedge T_k\rangle\wedge\omega^{n-m}
 :=\lim_{L\to\infty}\one_{O_L}
 \bigwedge_{i=1}^k\ddc w_{i,L}\wedge\omega^{n-m}.
\]
Indeed, for any K\"ahler form $D$ on $X$, by \eqref{eq:trunc},
\[
\begin{aligned}
 &\one_{O_L}\bigwedge_{i=1}^k\ddc w_{i,L}
       \wedge D^{m-k}\wedge\omega^{n-m}\\
 &\quad\nearrow
 \langle T_1\wedge\cdots\wedge T_k\wedge D^{m-k}\rangle
       \wedge\omega^{n-m}.
\end{aligned}
\]
Taking $D=\omega$, we see easily that $\one_{O_L}\bigwedge_{i=1}^k\ddc w_{i,L}\wedge\omega^{n-k}$ has locally uniformly bounded mass and the limit is a well-defined positive current, which puts no mass on $m$-polar sets.
The corresponding Plurifine locality, symmetry and multilinearity follow directly
from Lemma~\ref{lem:plurifine-locality} and Lemma~\ref{lem:max-mixed}.

It suffices to prove closedness for $k=m-1$. Indeed, applying
this case to $T_1,\ldots,T_k$ and $m-1-k$ copies of $D$, we obtain
\[
\begin{aligned}
 &d\big(\langle T_1\wedge\cdots\wedge T_k\rangle
                 \wedge\omega^{n-m}\big)\wedge D^{m-1-k}\\
 &\quad=d\big(\langle T_1\wedge\cdots\wedge T_k
                 \wedge D^{m-1-k}\rangle\wedge\omega^{n-m}\big)=0.
\end{aligned}
\]
Since $D$ is arbitrary, the desired closedness follows.

Assume $k=m-1$. By multilinearity and
\[
 T_i=(\chi_i+C\omega+\ddc u_i)-C\omega,
\]
where $C>0$ is sufficiently large, we may assume that all
$\chi_i$ are K\"ahler forms. We also assume that $\sup_Xu_i=0$ and
choose $B>0$ such that $\sum_{i=1}^{m-1}\chi_i\le B\omega$. For $L>0$, set $u_{i,L}:=\max(u_i,-L)$, and
\[
 T_L=\bigwedge_{i=1}^{m-1}(\chi_i+\ddc u_{i,L})
                      \wedge\omega^{n-m},\qquad
 \rho_L=\max\left\{1+\frac1L\sum_{i=1}^{m-1}u_i,0\right\}.
\]
Then $T_L$ is a closed positive current and by Stokes' theorem,
\[
 \int_X\omega\wedge T_L
 =\int_X\chi_1\wedge\cdots\wedge\chi_{m-1}
                  \wedge\omega^{n-m+1}=:C_0.
\]
Since $\{\rho_L>0\}\subset\bigcap_{i=1}^{m-1}\{u_i>-L\}$, the plurifine locality and the monotone convergence yield that
\[
\begin{aligned}
 \rho_LT_L
 &=\rho_L\langle T_1\wedge\cdots\wedge T_{m-1}\rangle
                    \wedge\omega^{n-m}\\
 &\nearrow\langle T_1\wedge\cdots\wedge T_{m-1}\rangle
                    \wedge\omega^{n-m}.
\end{aligned}
\]

Since $\rho_L\in\SH_m(X,\frac BL\omega,\omega)$, we can take smooth approximations $v_j\in\SH_m(X,\frac BL\omega,\omega)$
decreasing to $\rho_L$ thanks to \cite{LN}. For $j$ sufficiently large, we have
$0\le v_j\le2$. An integration by parts gives
\[
 \int_Xdv_j\wedge d^cv_j\wedge T_L
 =-\int_Xv_j\ddc v_j\wedge T_L
 \le\frac BL\int_Xv_j\omega\wedge T_L
 \le\frac{2BC_0}{L}.
\]
For any smooth real $1$-form $\eta$, the Cauchy--Schwarz
inequality yields
\[
\begin{aligned}
 \left|\int_Xv_jd\eta\wedge T_L\right|
 &=\left|\int_Xdv_j\wedge\eta\wedge T_L\right|\\
 &\le C_\eta
 \left(\int_Xdv_j\wedge d^cv_j\wedge T_L\right)^{1/2}
 \left(\int_X\omega\wedge T_L\right)^{1/2}\\
 &\le\frac{C'_\eta}{\sqrt L}.
\end{aligned}
\]
Letting $j\to\infty$ and then $L\to\infty$, we obtain
\[
 \int_Xd\eta\wedge
 \langle T_1\wedge\cdots\wedge T_{m-1}\rangle
 \wedge\omega^{n-m}=0,
\]
which proves the desired closedness.
\end{proof}

\begin{lemma}\label{lem:limit}
Let $U$ be a coordinate ball of $X$, let $\mu$ be a positive Radon
measure on $U$ that vanishes on $m$-polar sets, and let
$w_j,w\in\SH_m(U,\omega)$. Suppose that $\{w_j\}_{j\geq 1}$ is a
monotone sequence, locally uniformly bounded above, and converges
$dV$-almost everywhere to $w$. If $\mathcal H(w_j)\ge h_j\,d\mu$
for some measurable functions $h_j\ge0$ with $h_j\to h$
$\mu$-almost everywhere, then $\mathcal H(w)\ge h\,d\mu$.
\end{lemma}

\begin{proof}
If $w_j$ is decreasing, it converges pointwise to $w$. If it is
increasing, then $w=(\sup_j w_j)^*$, and the set
$\{\sup_j w_j<w\}$ is $m$-polar by \cite[Theorem~7.8]{KN}.
Thus $w_j\to w$ $\mu$-almost everywhere in both cases.

Fix $L>0$ and set $w_{j,L}=\max(w_j,-L)$. By
Lemma~\ref{lem:plurifine-locality}, we have
\begin{equation}\label{eq:HwjL}
    \mathcal H(w_{j,L})\ge\one_{\{w_j>-L\}}h_j\,d\mu,
\end{equation}
and the
monotone convergence theorem \cite[Lemmas~5.1, Lemma~5.4]{KN} gives
$\mathcal H(w_{j,L})\rightharpoonup\mathcal H(w_L)$ on $U$.
For $\mu$-almost every $x\in\{w>-L\}$, we have $w_j(x)>-L$
for all sufficiently large $j$. Since $h_j\ge0$ and $h_j\to h$
$\mu$-almost everywhere, it follows that
\[
 \liminf_{j\to\infty}\bigl(\one_{\{w_j>-L\}}h_j\bigr)
 \ge \one_{\{w>-L\}}h
 \qquad \mu\text{-almost everywhere on }U.
\]
Consequently, for every $0\le\varphi\in C_c(U)$, we can use the weak
convergence $\mathcal H(w_{j,L})\rightharpoonup\mathcal H(w_L)$, \eqref{eq:HwjL} and Fatou's lemma to write
\[
 \int_U\varphi\,\mathcal H(w_L)
 =\lim_{j\to\infty}\int_U\varphi\,\mathcal H(w_{j,L})
 \ge\liminf_{j\to\infty}\int_{\{w_j>-L\}}\varphi h_j\,d\mu
 \ge\int_{\{w>-L\}}\varphi h\,d\mu.
\]
Since $\mu(\{w=-\infty\})=0$, letting $L\to\infty$ and using the definition of non-$m$-polar products we get $\mathcal H(w)\ge h\,d\mu$.
\end{proof}

\subsubsection{Monotonicity of non-\texorpdfstring{$m$}{m}-polar total mass and the comparison principle}
\label{sec:mass}

Let $(X,\omega)$ be a compact K\"ahler manifold and let $\chi$ be a smooth closed real $(1,1)$-form. We say that $u\in\SH_m(X,\chi,\omega)$ is more singular than $v\in\SH_m(X,\chi,\omega)$ if $u\le v+C$ for some
constant $C$. We say that they have the \emph{same singularity type} if $u-C\le v\le u+C$ for some constant $C$. We establish the monotonicity of mixed Hessian mass for non-$m$-polar products, which will imply the (partial) comparison principle in the full mass class.

\begin{lemma}\label{lem:mass}\label{lem:hessian-mixed-monotonicity}
\leavevmode
\begin{enumerate}[(i)]
\item Let $\chi_i$ be smooth closed real $(1,1)$-forms and let
$u_i,v_i\in\SH_m(X,\chi_i,\omega)$ with $u_i\le v_i+C_i$ for
$1\le i\le m$. Then
\[
 \int_X H_{\chi,m}(u_1,\ldots,u_m)
 \le \int_X H_{\chi,m}(v_1,\ldots,v_m),
 \qquad \chi=(\chi_1,\ldots,\chi_m).
\]
In particular, the mixed Hessian mass depends only on the singularity
type of each potential.

\item Let $u,v\in\SH_m(X,\chi,\omega)$. If $u$ has full mass, then
\begin{equation}\label{eq:comp}
 \int_{\{u<v\}}H_{\chi,m}(v)\le\int_{\{u<v\}}H_{\chi,m}(u).
\end{equation}
Moreover, for any fixed $w_2,\ldots,w_m\in\SH_m(X,\chi,\omega)$, if
\[
 \int_X H_{\chi,m}(u,w_2,\ldots,w_m)
 =\int_X H_{\chi,m}(V,w_2,\ldots,w_m),
\]
then
\begin{equation}\label{eq:hessian-partial-comparison}
 \int_{\{u<v\}}H_{\chi,m}(v,w_2,\ldots,w_m)
 \le\int_{\{u<v\}}H_{\chi,m}(u,w_2,\ldots,w_m).
\end{equation}
\end{enumerate}
\end{lemma}

\begin{proof}
\emph{(i)} We first prove the diagonal case. 
We write $\mathcal M_\chi(\varphi):=\int_X H_{\chi,m}(\varphi)$. We first claim that
$\mathcal M_\chi(\varphi)=\mathcal M_\chi(\psi)$ whenever
$\varphi,\psi\in\SH_m(X,\chi,\omega)$ agree on an open set $O\subset X$ and
are both bounded below outside $O$ (cf.\ \cite[Lemma~4.1]{LuCap}).

Choose $s>0$ large enough such that $\theta=\chi+s\omega>0$. Then constant
functions belong to $\SH_m(X,\theta,\omega)$, so Stokes' theorem yields that the bounded
$\theta$-potentials $\max(\varphi,-L)$ and $\max(\psi,-L)$ have the same total
Hessian mass. Namely,
$\mathcal M_\theta(\max(\varphi,-L))=\mathcal M_\theta(\max(\psi,-L))
=\int_X\theta^m\wedge\omega^{n-m}$.
Since $\varphi=\psi$ on the open set $O$, we have
$\{\varphi\le -L\}=\{\psi\le -L\}\subset O$ for $L$ sufficiently large.
The Hessian measures of $\max(\varphi,-L)$ and $\max(\psi,-L)$ coincide
on $O$, and in particular on $\{\varphi\le -L\}$. It follows that
\[
 \int_{\{\varphi>-L\}} H_{\theta,m}(\max(\varphi,-L))
 = \int_{\{\psi>-L\}} H_{\theta,m}(\max(\psi,-L)).
\]
Letting $L\to\infty$, we arrive at $\mathcal M_\theta(\varphi)=\mathcal M_\theta(\psi)$. Locally, we can write $\chi=\ddc b$ and $\omega=\ddc\rho$,
and put $f=\varphi+b$. Since $f_L$ is locally bounded, the symmetry and
multilinearity of the Hessian product give
\[
 \mathcal H(f_L+s\rho)
 =\sum_{k=0}^m\binom{m}{k}s^{m-k}
   \mathcal H\bigl(\underbrace{f_L,\ldots,f_L}_{k},
                  \underbrace{\rho,\ldots,\rho}_{m-k}\bigr).
\]
On the set $\{f>-L\}$, we have $f_L=f$, 
then by Lemma~\ref{lem:plurifine-locality}, we can thus
replace $f_L$ by $f$ in each of the above products
on this set. As the sets $\{f>-L\}$ increase to $\{f>-\infty\}$,
we obtain
\[
 H_{\chi+s\omega,m}(\varphi)
 =\sum_{k=0}^m\binom{m}{k}s^{m-k}
   \langle(\chi+\ddc\varphi)^k\rangle\wedge\omega^{n-k}
 \qquad\text{on }\{\varphi>-\infty\}.
\]
The same argument applies to $\psi$.

Set $E:=\{\varphi>-\infty\}\cap\{\psi>-\infty\}$. Since $X\setminus E$
is $m$-polar, integrating on $E$ we get, for all
sufficiently large $s$,
\[
\begin{aligned}
 \sum_{k=0}^m\binom{m}{k}s^{m-k}
   \int_E\langle(\chi+\ddc\varphi)^k\rangle\wedge\omega^{n-k}
 &=\mathcal M_{\chi+s\omega}(\varphi)
  =\mathcal M_{\chi+s\omega}(\psi)\\
 &=\sum_{k=0}^m\binom{m}{k}s^{m-k}
   \int_E\langle(\chi+\ddc\psi)^k\rangle\wedge\omega^{n-k}.
\end{aligned}
\]
Comparing the constant terms gives
$\mathcal M_\chi(\varphi)=\mathcal M_\chi(\psi)$.

Without loss of generality, we may assume that $u\le v\le 0$ . Fix $k>0$ large enough such
that $\chi+k\omega>0$. For $0<\varepsilon<1$, put $\chi_\varepsilon=\chi+\varepsilon k\omega$ and $v_\varepsilon=(1-\varepsilon)v$. Both $u$ and $v_\varepsilon$ belong to $\SH_m(X,\chi_\varepsilon,\omega)$. Define $w_j=\max(u,v_\varepsilon-j)\in\SH_m(X,\chi_\varepsilon,\omega)$ for $j\geq 1$. 

On the open set
$\{v<-j/\varepsilon\}$, $w_j$ coincides with $v_\varepsilon-j$, both $w_j$ and $v_\varepsilon-j$ are bounded
below by $-j/\varepsilon$ outside this set. Applying the claim to $w_j$ and
$v_\varepsilon-j$, together with Lemma~\ref{lem:plurifine-locality} on $\{u>v_\varepsilon-j\}$, we find that
\[
 \int_{\{u>v_\varepsilon-j\}} H_{\chi_\varepsilon,m}(u)
 \le \mathcal M_{\chi_\varepsilon}(w_j)
 = \mathcal M_{\chi_\varepsilon}(v_\varepsilon).
\]

Since $u\le v\le0$, it follows that 
$\{u>v_\varepsilon-j\}\nearrow\{u>-\infty\}$ as
$j\to\infty$. This gives
$\mathcal M_{\chi_\varepsilon}(u)\le\mathcal M_{\chi_\varepsilon}(v_\varepsilon)$.
Letting $\varepsilon\downarrow 0$, we obtain that 
$\mathcal M_\chi(u)\le\mathcal M_\chi(v)$.

Now we deal with the mixed case.  Without loss of generality, we may assume $u_i\le v_i$ after adding constants. For each integer $j\ge1$, define
\[
 w_{i,j}=\max(u_i,v_i-j),\qquad
 E_j=\bigcap_{i=1}^m\{u_i>v_i-j\}.
\]
As $v_i-j\le w_{i,j}\le v_i$, from the diagonal case, we have  for all $t_i>0$,
\[
 \mathcal M_{\sum_{i=1}^m t_i\chi_i}
       \Bigl(\sum_{i=1}^m t_iw_{i,j}\Bigr)
 =\mathcal M_{\sum_{i=1}^m t_i\chi_i}
       \Bigl(\sum_{i=1}^m t_iv_i\Bigr).
\]
Comparing the coefficients of $t_1\cdots t_m$ and using
Lemma~\ref{lem:plurifine-locality}, we get
\[
\begin{aligned}
 \int_{E_j}H_{\chi,m}(u_1,\ldots,u_m)
 &\le\int_X H_{\chi,m}(w_{1,j},\ldots,w_{m,j})\\
 &=\int_X H_{\chi,m}(v_1,\ldots,v_m).
\end{aligned}
\]
Letting $j\to\infty$ proves (i), since
$X\setminus\bigcup_{j=1}^\infty E_j$ is $m$-polar.

\smallskip
\noindent\emph{(ii)}
If $u$ has full mass, then so does $\max(u,v)$ by (i).
Integrating \eqref{eq:max} over $X$ gives \eqref{eq:comp}.

To prove \eqref{eq:hessian-partial-comparison}, for any
$\varepsilon>0$, put $u_\varepsilon=\max(u,v-\varepsilon)$.
By (i), we have
\[
\begin{aligned}
 \int_X H_{\chi,m}(u,w_2,\ldots,w_m)
 &\le\int_X H_{\chi,m}(u_\varepsilon,w_2,\ldots,w_m)\\
 &\le\int_X H_{\chi,m}(V,w_2,\ldots,w_m)\\
 &=\int_X H_{\chi,m}(u,w_2,\ldots,w_m).
\end{aligned}
\]
Thus Lemma~\ref{lem:plurifine-locality} gives
\[
\begin{aligned}
 \int_X H_{\chi,m}(u,w_2,\ldots,w_m)
 &=\int_X H_{\chi,m}(u_\varepsilon,w_2,\ldots,w_m)\\
 &\ge\int_{\{u>v-\varepsilon\}}H_{\chi,m}(u,w_2,\ldots,w_m)\\
 &\quad+\int_{\{u<v-\varepsilon\}}H_{\chi,m}(v,w_2,\ldots,w_m).
\end{aligned}
\]
Consequently,
\[
 \int_{\{u<v-\varepsilon\}}H_{\chi,m}(v,w_2,\ldots,w_m)
 \le\int_{\{u\le v-\varepsilon\}}H_{\chi,m}(u,w_2,\ldots,w_m).
\]
Letting $\varepsilon\downarrow0$ gives
\eqref{eq:hessian-partial-comparison}.
\end{proof}

\subsection{Full mass solutions for non-\texorpdfstring{$m$}{m}-polar measures}\label{sec:exist}

We give a Perron-envelope type construction of full-mass solutions for
arbitrary non-$m$-polar measures in $(\omega,m)$-big classes. This provides
an alternative method to the variational approach developed for complex
Monge--Amp\`ere equations in \cite{BBGZ}, and later adapted to complex Hessian
equations in \cite{LN}.

\begin{theorem}[$=$ Theorem~\ref{intro-prop:exist}]\label{prop:exist}
Assume that $[\chi]$ is $(\omega,m)$-big. For every positive Radon
measure $\mu$ on $X$ that vanishes on $m$-polar sets and satisfies
$\mu(X)=M$, there exists a unique $u\in\SH_m(X,\chi,\omega)$ such that
\[
 H_{\chi,m}(u)=\mu,\qquad \sup_X u=0.
\]
\end{theorem}

\begin{proof}[Proof of existence in Theorem~\ref{prop:exist}]
For each integer $j\ge 1$, set $F_j(t)=(1+t/j)_+$, with
$F_j(-\infty)=0$. Consider the envelope $U_j=(\sup\mathcal S_j)^*$ of
the family
\[
 \mathcal S_j=\big\{u\in\SH_m(X,\chi,\omega): u\le 0,\quad
 H_{\chi,m}(u)\ge F_j(u)^m\,d\mu\big\}.
\]
Since $V\le 0$ and $F_j$ vanishes on $(-\infty,-j]$, we get
$V-j\in\mathcal S_j$. By \eqref{eq:max}, it is easy to see that
$\mathcal S_j$ is closed under finite maxima. Choquet's lemma and
Lemma~\ref{lem:limit} therefore imply that $U_j\in\mathcal S_j$.
Moreover, $V-j\le U_j\le V$ and hence $U_j$ has full mass $M$ by
Lemma~\ref{lem:mass}. Since $F_j(t)$ is nondecreasing in $j$ for $t\le0$,
we have $\mathcal S_{j+1}\subset\mathcal S_j$, and hence $U_{j+1}\le U_j$. We prove the following claim.

\smallskip
\noindent\textbf{Claim.} $\sup_X U_j=0$ for every $j\ge1$.

Fix $j$ and write $U=U_j$. It is easy to see that it suffices to prove the
following for every $t<0$:
\begin{equation}\label{eq:hessian-supersolution}
 H_{\chi,m}(U)\le F_j(t)^m\mu
 \quad\text{on }\{U<t\}.
\end{equation}
Indeed, since $U$ has full mass and $\mu(X)=M$, we have
\[
\begin{aligned}
 \int_{\{U\ge t\}}H_{\chi,m}(U)
 &=M-\int_{\{U<t\}}H_{\chi,m}(U)\\
 &\ge M-F_j(t)^m\mu(\{U<t\})\\
 &\ge (1-F_j(t)^m)M>0.
\end{aligned}
\]
Thus $\sup_XU\ge t$ for every $t<0$, hence $\sup_XU=0$.

We now prove \eqref{eq:hessian-supersolution}. Fix $t<0$ and
$x\in\{U<t\}$. Write $\chi=\ddc b$ near $x$. Since $U$ is upper
semicontinuous and $b$ is smooth, we can choose sufficiently small
coordinate ball $D=B(x,r)$ and add a constant to $b$ so that
$\inf_{\overline D}b=0$ and $w:=U+b<t$ on $\overline D$.
Our aim is to prove that, for all $D=B(x,r)$, with $r$ sufficiently small, we have
\begin{equation}\label{eq:Fj-mu-2}
    \int_D H_{\chi,m}(U)=\int_D\mathcal H(w)
 \le F_j(t)^m\mu(D).
\end{equation}
Indeed, if \eqref{eq:Fj-mu-2} is proved, writing $\sigma=H_{\chi,m}(U)$, dividing by $(\sigma+\mu)(D)$ and then letting $r\downarrow0$, the Lebesgue differentiation theorem for Radon measures yields that
\begin{equation}\label{eq:leb-diff}
 \frac{d\sigma}{d(\sigma+\mu)}(x)
 \le F_j(t)^m\frac{d\mu}{d(\sigma+\mu)}(x)
\end{equation}
for $(\sigma+\mu)$-almost every $x\in\{U<t\}$. Thus, for every Borel set $E\subset\{U<t\}$, we have
\[
 \sigma(E)
 =\int_E\frac{d\sigma}{d(\sigma+\mu)}\,d(\sigma+\mu)
 \le F_j(t)^m\int_E\frac{d\mu}{d(\sigma+\mu)}\,d(\sigma+\mu)
 =F_j(t)^m\mu(E),
\]
which proves \eqref{eq:hessian-supersolution} and hence the claim.

It remains to prove \eqref{eq:Fj-mu-2}. We shall construct a sequence of bounded
$(\omega,m)$-subharmonic functions $v_\ell$ decreasing to $w$ on $D$
such that $\int_D\mathcal H(v_\ell)\le F_j(t)^m\mu(D)$ and then pass to the limit.

Choose continuous functions $\varphi_\ell$ on $\partial D$ decreasing
to $w|_{\partial D}$, with $w<\varphi_\ell\le t$ on $\partial D$.
By \cite[Theorem~1.3]{LN}, there exists
$\xi\in\SH_m(X,\omega,\omega)$ such that
\[
 H_{\omega,m}(\xi)
 =\langle(\omega+\ddc\xi)^m\rangle\wedge\omega^{n-m}
 =a\mu,\qquad a:=\frac{\mbox{Vol}_\omega(X)}{M}.
\]
Write $\omega=\ddc\rho_\omega$ near $\overline D$ and set
$p=a^{-1/m}(\xi+\rho_\omega)-C$, where $C$ is chosen so that
$p\le-1$ on $D$. Then $p\in\SH_m(D,\omega)$ and
\[
 \mathcal H(p)
 =\langle(\ddc p)^m\rangle\wedge\omega^{n-m}
 =a^{-1}\bigl(H_{\omega,m}(\xi)\bigr)\big|_D
 =\mu|_D.
\]

Put $\rho(z)=|z-x|^2-r^2$ and $E_\ell=\{p>\ell\rho\}\subset D$.
Since $E_\ell\uparrow D\cap\{p>-\infty\}$ and $\mu$ vanishes on
$m$-polar sets, we have $\one_{E_\ell}\mu\uparrow\mu|_D$.
The function $\max(p,\ell\rho)$ is bounded, has zero boundary values,
and satisfies
\[
 \mathcal H(\max(p,\ell\rho))
 \ge \one_{E_\ell}\mu
 \ge F_j(t)^m\one_{E_\ell}\mu,
\]
thanks to Lemma~\ref{lem:plurifine-locality}. This means that
$\max(p,\ell\rho)$ is a subsolution in the sense of
\cite[Section~8]{KN}, so we can apply \cite[Theorem~8.7]{KN} to obtain
$h_\ell\in\SH_m(D,\omega)\cap L^\infty(\overline{D})$ such that
\begin{equation}\label{eq:solution_hl}
 \mathcal H(h_\ell)=F_j(t)^m\one_{E_\ell}\mu \quad\text{in }D,
 \qquad
 \lim_{D\ni z\to y}h_\ell(z)=\varphi_\ell(y)
 \quad\text{for }y\in\partial D.
\end{equation}
The comparison principle \cite[Corollary~6.2]{KN} now implies
$h_{\ell+1}\le h_\ell\le t$.

Set $v_\ell=\max(w,h_\ell)$. As $\varphi_\ell>w$ on $\partial D$,
we have $v_\ell=h_\ell$ near $\partial D$, so we can apply
Stokes' theorem to write
\begin{equation}\label{eq:mass-of-vl}
 \int_D\mathcal H(v_\ell)
 =\int_D\mathcal H(h_\ell)
 =F_j(t)^m\mu(E_\ell)\le F_j(t)^m\mu(D).
\end{equation}

The sequence $v_\ell$ decreases to a function $v\ge w$.
We prove that $v=w$ using the definition of the envelope $U$.
Since $b\ge0$ and $h_\ell\le t$, we have
$F_j(h_\ell-b)\le F_j(t)$. The definition of $w:=U+b$ yields
$\mathcal H(w)\ge F_j(w-b)^m\mu$, which together with
\eqref{eq:solution_hl} and \eqref{eq:max} gives
\[
\begin{aligned}
 \mathcal H(v_\ell)
 &\ge \one_{\{w\ge h_\ell\}}\mathcal H(w)
     +\one_{\{w<h_\ell\}}\mathcal H(h_\ell)\\
 &\ge \one_{E_\ell\cap\{w\ge h_\ell\}}F_j(w-b)^m\mu
     +\one_{E_\ell\cap\{w<h_\ell\}}F_j(h_\ell-b)^m\mu\\
 &= \one_{E_\ell}F_j(v_\ell-b)^m\mu.
\end{aligned}
\]
Since $\one_{E_\ell}F_j(v_\ell-b)^m\to F_j(v-b)^m$
$\mu$-almost everywhere on $D$, Lemma~\ref{lem:limit} yields that
\begin{equation}\label{eq:ieq-for-v}
 \mathcal H(v)\ge F_j(v-b)^m\mu.
\end{equation}
For each $y\in\partial D$, since $v\le v_\ell$, we have
\[
 \limsup_{D\ni z\to y}v(z)\le\varphi_\ell(y)
 \quad\text{for every }\ell.
\]
Letting $\ell\to\infty$, we get that
$\limsup_{D\ni z\to y}(v-b)(z)\le U(y)$.
By the gluing lemma \cite[Lemma~2.8]{KN},
\[
 \widetilde U=
 \begin{cases}
 v-b & \text{on }D,\\
 U & \text{on }X\setminus D
 \end{cases}
 \qquad\text{belongs to }\SH_m(X,\chi,\omega).
\]
We have $U\le\widetilde U\le0$, and \eqref{eq:ieq-for-v} gives
$H_{\chi,m}(\widetilde U)\ge F_j(\widetilde U)^m\mu$ on $D$.
On $X\setminus D$, where $\widetilde U=U$, applying
\eqref{eq:max} to $\max(U,\widetilde U)=\widetilde U$ yields that
$H_{\chi,m}(\widetilde U)\ge H_{\chi,m}(U)$.
Overall, we have proved that $\widetilde U\in\mathcal S_j$.
By the definition of $U$, we also have $\widetilde U\le U$.
It follows that $v=U+b=w$ on $D$.

It remains to pass to the limit in \eqref{eq:mass-of-vl}.
For $L>0$, put
$\eta_L=(1+w/L)_+\in\SH_m(D,\omega)\cap L^\infty(\overline{D})$.
It is clear that $\eta_L$ vanishes on $\{w\le-L\}$.
Since $\max(v_\ell,-L)\downarrow\max(w,-L)$, we can use
\cite[Lemma~5.1(b)]{KN} and Lemma~\ref{lem:plurifine-locality}
to derive
\[
 \eta_L\mathcal H(v_\ell)\rightharpoonup\eta_L\mathcal H(w)
 \quad\text{on }D.
\]
As $0\le\eta_L\le1$, we obtain from \eqref{eq:mass-of-vl} that
\[
 \int_D\eta_L\mathcal H(w)
 \le\liminf_{\ell\to\infty}\int_D\eta_L\mathcal H(v_\ell)
 \le F_j(t)^m\mu(D).
\]
Now $\eta_L\uparrow\one_{\{w>-\infty\}}$, and $\mathcal H(w)$ vanishes on $\{w=-\infty\}$. Thus, letting $L\to\infty$, we get
\[
 H_{\chi,m}(U)(B(x,r))=\int_D\mathcal H(w)
 \le F_j(t)^m\mu(B(x,r))
\]
for every sufficiently small $r>0$, which completes the proof of \eqref{eq:Fj-mu-2} and hence the claim follows.

\smallskip
Finally, since $U_{j+1}\leq U_j\leq 0$ are upper semi-continuous with
$\sup_X U_j=0$, the decreasing limit
$u:=\lim_{j\to\infty}U_j$ belongs to $\SH_m(X,\chi,\omega)$ and
satisfies $\sup_X u=0$. On $\{u>-\infty\}$, we have
$u\le U_j\le0$, and $F_j(U_j)\to1$. Since $\mu(\{u=-\infty\})=0$,
Lemma~\ref{lem:limit} then yields $H_{\chi,m}(u)\ge\mu$.
Since $u\le V$, Lemma~\ref{lem:mass} gives
$\int_X H_{\chi,m}(u)\le M=\mu(X)$, and hence equality follows.
\end{proof}

\begin{proof}[Proof of uniqueness in Theorem~\ref{prop:exist}]
Let $u,v\in\SH_m(X,\chi,\omega)$ satisfy
$H_{\chi,m}(u)=H_{\chi,m}(v)=\mu$ with $\mu(X)=M$.
We adapt the idea of Dinew and Lu \cite{DL}.

\smallskip
\noindent\textbf{Claim.}
Fix $w_2,\ldots,w_m\in\SH_m(X,\chi,\omega)$ and let $E=\{u<v\}$.
If
\[
 \int_X H_{\chi,m}(u,w_2,\ldots,w_m)
 =\int_X H_{\chi,m}(V,w_2,\ldots,w_m)
\]
and
\[
 \one_E H_{\chi,m}(u,w_2,\ldots,w_m)
 \le\one_E H_{\chi,m}(v,w_2,\ldots,w_m),
\]
then for every $w\in\SH_m(X,\chi,\omega)$, we have
\begin{equation}\label{eq:hessian-unique-comparison}
 \int_E H_{\chi,m}(w,w_2,\ldots,w_m)
 \le\int_E H_{\chi,m}(u,w_2,\ldots,w_m).
\end{equation}

Indeed, fix $j\ge1$ and put $u_j=\max(u,w-j)$.
For $0<t<1$, set
\[
\begin{aligned}
 E_t
 &=\{(1-t)u+tu_j<(1-t)v+t(w-j)\}\\
 &=\left\{u+\frac{t}{1-t}(u_j-w+j)<v\right\}.
\end{aligned}
\]
Since $u_j-w+j\ge0$, we have $E_t\uparrow E$ as $t\downarrow0$ up to an $m$-polar set.
By Lemma~\ref{lem:mass}~(i), we can write
\[
\begin{aligned}
 \int_X H_{\chi,m}(u,w_2,\ldots,w_m)
 &\le\int_X H_{\chi,m}((1-t)u+tu_j,w_2,\ldots,w_m)\\
 &\le\int_X H_{\chi,m}(u_j,w_2,\ldots,w_m)\\
 &\le\int_X H_{\chi,m}(V,w_2,\ldots,w_m)\\
 &=\int_X H_{\chi,m}(u,w_2,\ldots,w_m).
\end{aligned}
\]
Thus \eqref{eq:hessian-partial-comparison} and multilinearity
(Lemma~\ref{lem:max-mixed}) give
\[
\begin{aligned}
 &(1-t)\int_{E_t}H_{\chi,m}(v,w_2,\ldots,w_m)
   +t\int_{E_t}H_{\chi,m}(w,w_2,\ldots,w_m)\\
 &\quad=\int_{E_t}H_{\chi,m}((1-t)v+t(w-j),w_2,\ldots,w_m)\\
 &\quad\le\int_{E_t}H_{\chi,m}((1-t)u+tu_j,w_2,\ldots,w_m)\\
 &\quad=(1-t)\int_{E_t}H_{\chi,m}(u,w_2,\ldots,w_m)
   +t\int_{E_t}H_{\chi,m}(u_j,w_2,\ldots,w_m)\\
 &\quad\le(1-t)\int_{E_t}H_{\chi,m}(v,w_2,\ldots,w_m)
   +t\int_{E_t}H_{\chi,m}(u_j,w_2,\ldots,w_m),
\end{aligned}
\]
where the last inequality follows from $E_t\subset E$ and
the assumption in the claim. Consequently,
\[
 \int_{E_t}H_{\chi,m}(w,w_2,\ldots,w_m)
 \le\int_{E_t}H_{\chi,m}(u_j,w_2,\ldots,w_m).
\]
Letting $t\downarrow0$ and using
Lemma~\ref{lem:plurifine-locality} on $\{u>w-j\}$, we get
\[
\begin{aligned}
 \int_E H_{\chi,m}(w,w_2,\ldots,w_m)
 &\le\int_E H_{\chi,m}(u_j,w_2,\ldots,w_m)\\
 &\le\int_E H_{\chi,m}(u,w_2,\ldots,w_m)\\
 &\quad+\int_{\{u\le w-j\}}H_{\chi,m}(u_j,w_2,\ldots,w_m).
\end{aligned}
\]
Since $u_j$ and $u$ have the same mixed mass, we have
\[
\begin{aligned}
 &\int_{\{u\le w-j\}}H_{\chi,m}(u_j,w_2,\ldots,w_m)\\
 &\quad=\int_X H_{\chi,m}(u,w_2,\ldots,w_m)
       -\int_{\{u>w-j\}}H_{\chi,m}(u,w_2,\ldots,w_m)\\
 &\quad=\int_{\{u\le w-j\}}H_{\chi,m}(u,w_2,\ldots,w_m)
 \longrightarrow0
\end{aligned}
\]
as $j\to\infty$. This proves the claim.

\smallskip
\noindent\emph{Step 1.}
We show that $u-v$ is constant $\mu$-almost everywhere.
Fix $s\in\mathbb R$ and let $E=\{u<v+s\}$.
Take $w_2=\cdots=w_m=u$.
By Lemma~\ref{lem:mass}, we have
\[
 M=\int_X H_{\chi,m}(u)
 \le\int_X H_{\chi,m}(V,u,\ldots,u)
 \le\int_X H_{\chi,m}(V)=M.
\]
Moreover, \eqref{eq:mixed-type} gives
\[
 H_{\chi,m}(v+s,u,\ldots,u)\ge\mu=H_{\chi,m}(u).
\]
If $\mu(E)>0$, the existence part of Theorem~\ref{prop:exist}
gives $w\in\SH_m(X,\chi,\omega)$ such that
\[
 H_{\chi,m}(w)=\frac{M}{\mu(E)}\one_E\mu.
\]
Applying \eqref{eq:mixed-type} and
\eqref{eq:hessian-unique-comparison} with $v+s$ in place of $v$,
we obtain
\[
\begin{aligned}
 \left(\frac{M}{\mu(E)}\right)^{1/m}\mu(E)
 &\le\int_E H_{\chi,m}(w,u,\ldots,u)\\
 &\le\int_E H_{\chi,m}(u)=\mu(E).
\end{aligned}
\]
Hence
\[
 \mu\{u-v<s\}\in\{0,M\},\qquad\forall\,s\in\mathbb R.
\]
Since $u-v$ is finite $\mu$-almost everywhere, it is constant
$\mu$-almost everywhere. Adding a constant to $v$, we may assume
$\mu\{u\ne v\}=0$.

\smallskip
\noindent\emph{Step 2.}
Let $E=\{u<v\}$ and let $\rho\in\SH_m(X,\chi,\omega)$ have
minimal singularities. We show that
$\int_E H_{\chi,m}(\rho)=0$.

For $0\le r<m$, take
\[
 (w_2,\ldots,w_m)
 =(\underbrace{u,\ldots,u}_{m-1-r},
   \underbrace{\rho,\ldots,\rho}_{r}).
\]
Since $u$ has full mass and $\rho$ has the same singularity type
as $V$, Lemma~\ref{lem:mass} gives
\[
\begin{aligned}
 M=\int_X H_{\chi,m}(u)
 &\le\int_X H_{\chi,m}(u,w_2,\ldots,w_m)\\
 &\le\int_X H_{\chi,m}(V,w_2,\ldots,w_m)\\
 &\le\int_X H_{\chi,m}(V)=M.
\end{aligned}
\]
Suppose that
\[
 \int_E H_{\chi,m}
 \bigl(\underbrace{u,\ldots,u}_{m-r},
       \underbrace{\rho,\ldots,\rho}_{r}\bigr)=0.
\]
Then
\[
 \one_E H_{\chi,m}(u,w_2,\ldots,w_m)
 =0\le\one_E H_{\chi,m}(v,w_2,\ldots,w_m).
\]
Applying \eqref{eq:hessian-unique-comparison} with $w=\rho$,
we obtain
\[
\begin{aligned}
 &\int_E H_{\chi,m}
 \bigl(\underbrace{u,\ldots,u}_{m-r-1},
       \underbrace{\rho,\ldots,\rho}_{r+1}\bigr)\\
 &\quad=\int_E H_{\chi,m}(\rho,w_2,\ldots,w_m)\\
 &\quad\le\int_E H_{\chi,m}(u,w_2,\ldots,w_m)=0.
\end{aligned}
\]
Starting with $\int_E H_{\chi,m}(u)=\mu(E)=0$, we obtain
by induction that $\int_E H_{\chi,m}(\rho)=0$.

By the existence part of Theorem~\ref{prop:exist}, we can choose
$w\in\SH_m(X,\chi,\omega)$ satisfying
\[
 H_{\chi,m}(w)=\frac{M}{\operatorname{Vol}_\omega(X)}dV,
 \qquad \sup_Xw=0.
\]
Taking $\rho=\max(w,V-j)$, which has minimal singularities,
and using Lemma~\ref{lem:plurifine-locality}, we obtain
\[
\begin{aligned}
 \frac{M}{\operatorname{Vol}_\omega(X)}
 \int_{E\cap\{w>V-j\}}dV
 &=\int_{E\cap\{w>V-j\}}H_{\chi,m}(w)\\
 &=\int_{E\cap\{w>V-j\}}H_{\chi,m}(\rho)=0.
\end{aligned}
\]
Letting $j\to\infty$ gives $\operatorname{Vol}_\omega(E)=0$.
Exchanging $u$ and $v$, we obtain $u=v$ almost everywhere,
hence everywhere. Since the original potentials are both
normalized by their supremum, the constant added to $v$ is zero.
This completes the proof.
\end{proof}

\subsection{Proof of the volume-capacity estimates}\label{sec:vc}

We now combine Theorem~\ref{prop:exist} with Corollary~\ref{cor:compact-lq} to prove the
volume--capacity estimate, namely, Theorem~\ref{th:cap}. 

\begin{theorem}[$=$ Theorem~\ref{th:cap}]\label{th:cap-body}
Suppose that $[\chi]$ is $(\omega,m)$-big. For every $1<a<n/(n-m)$ there is a constant
$C_a=C_a(X,\omega,m,n,\chi,a)$ such that
\begin{equation}\label{eq:vc}
                   \mbox{Vol}_\omega(E)\le C_a\left(\frac{\mCap_{m,\chi,\omega}(E)}{M}\right)^a
\end{equation}
for every Borel set $E\subset X$.
\end{theorem}

\begin{proof}
Let $E\subset X$ be a Borel set. 
If $\mbox{Vol}_\omega(E)=0$, there is
nothing to prove, so we assume that $d:=\mbox{Vol}_\omega(E)>0$ and set
$q=ma\in(m,nm/(n-m))$. 
By Theorem~\ref{prop:exist}, there exists
$u_E\in\SH_m(X,\chi,\omega)$ solving
\begin{equation}\label{eq:auxiliary_equation}
    H_{\chi,m}(u_E)=\frac{M}{d}\one_E\,dV,\qquad \sup_X u_E=0.
\end{equation}
 
Define $T:=\left((\mbox{Vol}_\omega(X)+2C_q)/d\right)^{\frac{1}{q}}\geq 1$, where $C_q$ is the uniform constant in \eqref{eq:lq}. Then $|u_E|\ge T$ on $\{u_E\le -T\}$ and \eqref{eq:lq} imply
\begin{equation}\label{eq:estimate_sublevel_volume}
     \mbox{Vol}_\omega(E\cap\{u_E\le -T\})
 = \int_E \one_{\{u_E\le -T\}}\,dV
 \le \frac{1}{T^q}\int_E |u_E|^q\,dV
 \le \frac{C_q}{T^q}
 \le \frac d2.
\end{equation}
Set $w:=\max\{V-1,(1-T^{-1})V+T^{-1}u_E\}$, then $w$ satisfies $V-1\le w\le V$ and
is therefore a candidate in \eqref{eq:capdef}. On $\{u_E>-T\}$, $V\le 0$ implies $u_E>-T\ge V-T$, so $(1-T^{-1})V+T^{-1}u_E>V-1$ and hence 
$$
w=(1-T^{-1})V+T^{-1}u_E
$$ 
on $\{u_E>-T\}$. Since $\{u_E>-T\}\subset\{(1-T^{-1})V+T^{-1}u_E>V-1\}$, Lemma~\ref{lem:plurifine-locality} and Lemma~\ref{lem:max-mixed} yield that 
\begin{equation}\label{eq:measure_eq_sublevel}
 H_{\chi,m}(w)
 = H_{\chi,m}\big((1-T^{-1})V+T^{-1}u_E\big)
 \ge T^{-m}H_{\chi,m}(u_E)
 \quad\text{on }\{u_E>-T\}.
\end{equation}
Integrating over $E\cap\{u_E>-T\}$ and combining \eqref{eq:measure_eq_sublevel}, \eqref{eq:auxiliary_equation}, and \eqref{eq:estimate_sublevel_volume},  we obtain that
\[
 \mCap_{m,\chi,\omega}(E)
 \ge \int_{E\cap\{u_E>-T\}} H_{\chi,m}(w)
 \ge MT^{-m}\frac{\mbox{Vol}_\omega(E\cap\{u_E>-T\})}{d}
 \ge \frac{M}{2}T^{-m}.
\]
Combining the definition of $T$ with the above inequality we arrive at
\[
 d\le (\mbox{Vol}_\omega(X)+2C_q)
 \left(\frac{2\mCap_{m,\chi,\omega}(E)}{M}\right)^{q/m}
 = C_a\left(\frac{\mCap_{m,\chi,\omega}(E)}{M}\right)^a,
\]
which is \eqref{eq:vc}.
\end{proof}

\subsection{The relative bound}\label{sec:estimate}

In this subsection, we derive a uniform relative $L^\infty$ estimate for normalized solutions with $L^p$ right-hand side ($p>n/m$) by the  volume--capacity estimate \eqref{eq:vc}. Recall that $B>0$ is a constant such that $\chi<B\omega$.
\begin{proposition}\label{prop:bound}
Assume that $[\chi]$ is $(\omega,m)$-big and fix $M_\chi=\int_XH_{\chi,m}(V)>0$. Let $p>n/m$, $g\ge 0$ be such that $\int_X g\,dV=1$ and
$\|g\|_{L^p(dV)}\le A$. If $u\in\SH_m(X,\chi,\omega)$ solves
$H_{\chi,m}(u)=Mg\,dV$ with $\sup_X u=0$, then
\[
 V-C\le u\le V
\]
for a constant $C$ depending only on $(X,\omega),m,B,p$, and $A$.
\end{proposition}

\begin{proof}
 For $s>0$, set $E_s=\{u<V-s\}$ and write $|E|=\mbox{Vol}_\omega(E)$. Our aim is to find a uniform constant $S$, depending only on $(X,\omega),m,B,p$, and $A$, such that $|E_S|=0$.

Fix $0<t\le1$ and a candidate $\varphi\in\SH_m(X,\chi,\omega)$ with $V-1\le\varphi\le V$. Let  $w=(1-t)V+t\varphi-s$. Then it is clear that  $H_{\chi,m}(w)\ge t^mH_{\chi,m}(\varphi)$ on $X$, $V-s-t\le w\le V-s$ and $E_{s+t}\subset\{u<w\}\subset E_s$.

From the comparison principle \eqref{eq:comp} and the equation $H_{\chi,m}(u)=Mg\,dV$, we get that 
\[
 t^m\int_{E_{s+t}}H_{\chi,m}(\varphi)\le\int_{E_{s+t}}H_{\chi,m}(w)
 \le \int_{\{u<w\}}H_{\chi,m}(w)
 \le \int_{\{u<w\}}H_{\chi,m}(u)
 \le M\int_{E_s}g\,dV.
\]
Dividing by $M$ on both sides, then taking the supremum over $\varphi$, and applying H\"older's inequality, we obtain
\begin{equation}\label{eq:rec}
 \frac{t^m}{M}\,\mCap_{m,\chi,\omega}(E_{s+t})\le\int_{E_s}g\,dV\le A|E_s|^{1/p'},
\end{equation}
where $p'$ is the conjugate exponent of $p$, with $p'=1$ if $p=\infty$.

Since $p>n/m$, we may fix $a=a(n,m,p)$ such that $p'<a<n/(n-m)$. Applying the volume--capacity estimate \eqref{eq:vc} to $E_{s+t}$ and using \eqref{eq:rec}, we find
\[
 t^{ma}|E_{s+t}|\le C_a A^a |E_s|^{a/p'}.
\]
Denote $Y(s)=|E_s|^{1/(ma)}$, $\gamma=a/p'-1>0$, and $D=C_a^{1/(ma)}A^{1/m}$, then the above inequality can be written as
\begin{equation}\label{eq: decay estimate}
    tY(s+t)\le D\,Y(s)^{1+\gamma},\qquad s>0,\quad 0<t\le1.
\end{equation}
Since $V\le0$, we have $E_s\subset\{u<-s\}$, while \eqref{eq:lone} gives
 $Y(s)^{ma}=|E_s|\le\frac{1}{s}\int_X(-u)\,dV\le\frac{C_1}{s}$. Consequently, we can choose a large $s_0>0$, depending only on $(X,\omega),m,B,p$ and $A$, such that $D\,Y(s_0)^\gamma\le1/2$. 
Define $s_{j+1}=s_j+2^{-j\gamma}$ for $j\ge0$. We claim that $Y(s_j)\le2^{-j}Y(s_0)$. 

We prove the claim by induction. Indeed, if this holds at $j$, then
\[
 Y(s_{j+1})
 \le D\,2^{j\gamma}Y(s_j)^\gamma Y(s_j)
 \le D\,Y(s_0)^\gamma Y(s_j)
 \le \tfrac12 Y(s_j),
\]
where the first inequality follows from \eqref{eq: decay estimate}, and the second follows from the induction hypothesis. The proof of the claim is concluded.

As $s_j$ increase to $S=s_0+(1-2^{-\gamma})^{-1}$ and $Y$ is nonincreasing, we have $Y(S)\le2^{-j}Y(s_0)$ for every $j$, and hence $|E_S|=0$, which implies  $u\ge V-S$ almost everywhere, thus everywhere on $X$. 
\end{proof}

\begin{theorem}[$=$ Theorem~\ref{th:main}]\label{th:main-body}
Suppose that $[\chi]$ is $(\omega,m)$-big, $p>n/m$, $0\le g\in L^p(X,dV)$ and
$\int_Xg\,dV=1$. Then there is a unique normalized $u\in\SH_m(X,\chi,\omega)$ solving
$H_{\chi,m}(u)=Mg\,dV$ such that
\begin{equation}\label{eq:bound}
 V-C\le u\le V\quad\text{on }X,
\end{equation}
where $C$ depends only on $(X,\omega),\chi,m,n,p$ and the upper bound of
$\|g\|_{L^p(dV)}$.
\end{theorem}

\begin{proof}
Existence and uniquess follows from that of Theorem~\ref{prop:exist},
and \eqref{eq:bound} follows from Proposition~\ref{prop:bound}.
\end{proof}

\section{Subsolutions of complex Hessian equations}
\label{sec:hessian-subsolutions}

Throughout this section, $(X,\omega)$ is a compact
connected K\"ahler manifold of dimension $n$.
We fix $1<m<n$ and write $dV=\omega^n$. We fix a smooth closed real $(1,1)$-form $\chi$
such that $\SH_m(X,\chi,\omega)\ne\varnothing$, 
The notation $V$ and $M_\chi$ is as in \eqref{eq:VM}.

Solving auxiliary Hessian equations in the class $[\chi]$
by Theorem~\ref{prop:exist}, we construct the following  subsolution theorem
in the difference class $[\chi-B]$:

\Needspace{10\baselineskip}
\begin{theorem}[$=$ Theorem~\ref{intro:hessian-subsolution}]\label{th:hessian-subsolution}
Let $B\in\overline{\Gamma_m(\omega)}$ be a smooth closed real
$(1,1)$-form and let $f>0$ be a smooth function on $X$. If
\begin{equation}\label{eq:hessian-subsolution-condition}
 \int_X H_{\chi,m}(V)
 \ge m\int_X\langle(\chi+\ddc V)^{m-1}\rangle
                 \wedge B\wedge\omega^{n-m}+\int_X f\,dV,
\end{equation}
then there exists $u\in\SH_m(X,\chi-B,\omega)$ such that
\[
 H_{\chi-B,m}(u)\ge f\,dV,\qquad \sup_Xu=0.
\]
\end{theorem}

In the proofs we write
\[
 J:=\int_X\langle(\chi+\ddc V)^{m-1}\rangle
                  \wedge B\wedge\omega^{n-m}.
\]
Thus \eqref{eq:hessian-subsolution-condition} reads
$M_\chi\ge mJ+\int_X f\,dV$.

\subsection{Preliminary estimates}

We shall use the following linear characterization
of lower bounds for Hessian measures. In the following, we fix  the notation
$S_m(D):=D^m\wedge\omega^{n-m}/dV$.

\begin{lemma}\label{lem:hessian-linear-density}
Let $\theta$ be a smooth closed real $(1,1)$-form on $X$.
For $v\in\SH_m(X,\theta,\omega)$, we set $T=\theta+\ddc v$.
Given a nonnegative measurable function $g$,
it holds that
\begin{equation}\label{eq:hessian-linear-density}
 H_{\theta,m}(v)\ge g^m\,dV
 \quad\Longleftrightarrow\quad
 T\wedge E^{m-1}\wedge\omega^{n-m}
 \ge gS_m(E)^{(m-1)/m}\,dV,\qquad\forall\,E\in\Gamma_m(\omega),
\end{equation}
In particular,
\begin{equation}\label{eq:hessian-ac-identity}
 \bigl(H_{\theta,m}(v)\bigr)_{\rm ac}=S_m(T_{\rm ac})\,dV.
\end{equation}
\end{lemma}

\begin{proof}
By \cite[Lemma~4.1, Proposition~4.3]{FLZZ26b}, $T$ has measure
coefficients, $T_{\rm ac}(x)\in\overline{\Gamma_m(\omega_x)}$ almost
everywhere, and its singular part $T_{\rm sing}\ge0$.

Suppose first that $H_{\theta,m}(v)\ge g^m\,dV$.
Let $D$ be a smooth closed form on $X$ with $D\in\Gamma_m(\omega)$.
The mixed type inequality in Lemma~\ref{lem:max-mixed} yields that
\[
 \langle T\wedge D^{m-1}\rangle\wedge\omega^{n-m}
 \ge gS_m(D)^{(m-1)/m}\,dV.
\]
Fix $C>0$ such that $\theta\le C\omega$. Set
$v_L=\max(v,-L)\in\SH_m(X,C\omega,\omega)$ and $E_L=\{v>-L\}$.
Then Lemma~\ref{lem:plurifine-locality} gives
\[
\begin{aligned}
 &\one_{E_L}\langle(C\omega+\ddc v)\wedge D^{m-1}\rangle
                                         \wedge\omega^{n-m}\\
 &\qquad=\one_{E_L}(C\omega+\ddc v_L)\wedge D^{m-1}\wedge\omega^{n-m}
 \le (C\omega+\ddc v_L)\wedge D^{m-1}\wedge\omega^{n-m}.
\end{aligned}
\]
Since $C\omega+\ddc v=T+C\omega-\theta$, we can use multilinearity
and let $L\to\infty$ to write
\[
 T\wedge D^{m-1}\wedge\omega^{n-m}
 \ge \langle T\wedge D^{m-1}\rangle\wedge\omega^{n-m}
 \ge gS_m(D)^{(m-1)/m}\,dV.
\]
Taking the absolutely continuous part, we get
\begin{equation}\label{eq:Tac-1}
 \frac{T_{\rm ac}(x)\wedge D(x)^{m-1}\wedge\omega_x^{n-m}}{dV_x}
 \ge g(x)S_m(D(x))^{(m-1)/m}
\end{equation}
for almost all $x\in X$. Taking a countable $C^0$-dense family of
smooth closed forms in $\Gamma_m(\omega)$, we see that outside a common set $W$ of Lebesgue measure zero, \eqref{eq:Tac-1} holds for every such $D$.

By standard gluing, every $\alpha\in\Gamma_m(\omega_x)$
can be extended to a smooth closed form
$D\in\Gamma_m(\omega)$ on $X$ with $D(x)=\alpha$.
Indeed, on a small ball $U$ centered at $x$, choose a quadratic function
$q$ with $q(x)=0$ and $\ddc q(x)=\alpha$, and a local potential $\rho$
of $\omega$ with a strict minimum $\rho(x)=0$. For $C$ large, the Hessian
of the regularized maximum of $q+1$ and $C\rho$ is strictly $m$-positive,
equal to $\ddc q$ near $x$ and to $C\omega$ near $\partial U$. Thus,
\[
 D:=\begin{cases}
 \ddc\max_{\varepsilon}(q+1,C\rho), & \text{on } U,\\
 C\omega, & \text{on } X\setminus U,
 \end{cases}
\]
where $\max_{\varepsilon}$ denotes the regularized maximum with
$\varepsilon>0$ sufficiently small, is a smooth closed form in
$\Gamma_m(\omega)$ satisfying $D(x)=\alpha$.

Taking $D(x)=E(x)$ in \eqref{eq:Tac-1} for $x\in X\setminus W$ and using
$T_{\rm sing}\wedge E^{m-1}\wedge\omega^{n-m}\ge0$ proves the forward
implication of \eqref{eq:hessian-linear-density}.

Conversely, taking absolutely continuous parts as above, we obtain
for almost every $x\in X\setminus W$, where $W$ has zero Lebesgue measure,
\[
 \frac{T_{\rm ac}(x)\wedge D^{m-1}\wedge\omega_x^{n-m}}{dV_x}
 \ge g(x)S_m(D)^{(m-1)/m}
 \qquad\text{for every }D\in\Gamma_m(\omega_x).
\]
Fix $x\in X\setminus W$ and take
$D=T_{\rm ac}(x)+\varepsilon\omega_x\in\Gamma_m(\omega_x)$.
Then
\[
 S_m(D)\ge
 \frac{T_{\rm ac}(x)\wedge D^{m-1}\wedge\omega_x^{n-m}}{dV_x}
 \ge g(x)S_m(D)^{(m-1)/m}.
\]
Dividing by $S_m(D)^{(m-1)/m}>0$ and letting $\varepsilon\downarrow0$,
we get $S_m(T_{\rm ac})\ge g^m$ almost everywhere.
By \cite[Proposition~6.8]{FLZZ26b},
\begin{equation}\label{eq:hessian-ac}
 H_{\theta,m}(v)\ge S_m(T_{\rm ac})\,dV\ge g^m\,dV.
\end{equation}
Finally, for \eqref{eq:hessian-ac-identity}, we take $g^m\,dV=\bigl(H_{\theta,m}(v)\bigr)_{\rm ac}$.
Since $H_{\theta,m}(v)\ge g^m\,dV$, \eqref{eq:hessian-linear-density} gives the test inequalities for this
$g$. Taking $D=T_{\rm ac}(x)+\varepsilon\omega_x$ and letting
$\varepsilon\downarrow0$ as above, we obtain
\[
 \bigl(H_{\theta,m}(v)\bigr)_{\rm ac}
 =g^m\,dV\le S_m(T_{\rm ac})\,dV.
\]
The reverse inequality follows by taking the absolutely continuous
part of \eqref{eq:hessian-ac}, using \cite[Proposition~6.8]{FLZZ26b} again. This proves \eqref{eq:hessian-ac-identity}.
\end{proof}

\begin{remark}
In particular, Lemma~\ref{lem:hessian-linear-density} gives an affirmative
answer to the equivalence of (i) and (ii) in \cite[Question~7.1]{Sun26} of the second-named author when $\omega$ is K\"ahler, the same arguments work verbatim when $\omega$ is Hermitian.
\end{remark}

By homogeneity in $E$, it suffices to take $S_m(E)=1$
in \eqref{eq:hessian-linear-density}. We shall also apply the test
inequalities in \eqref{eq:hessian-linear-density} to $T-B$.

\begin{corollary}\label{cor:hessian-test-positivity}
Let $T=\theta+\ddc v$ be as in Lemma~\ref{lem:hessian-linear-density}
and let $B$ be a smooth closed real $(1,1)$-form on $X$.
Suppose that for some measurable function $g>0$ almost everywhere,
\[
 (T-B)\wedge E^{m-1}\wedge\omega^{n-m}
 \ge gS_m(E)^{(m-1)/m}\,dV,\qquad\forall\,E\in\Gamma_m(\omega).
\]
Then we have $(T-B)_{\rm ac}(x)\in\Gamma_m(\omega_x)$ for almost every $x\in X$,
$v\in\SH_m(X,\theta-B,\omega)$ and
\[
 H_{\theta-B,m}(v)\ge g^m\,dV.
\]
\end{corollary}

\begin{proof}
Taking absolutely continuous parts as in \eqref{eq:Tac-1},
we obtain for almost every $x\in X$,
\[
 \frac{(T-B)_{\rm ac}(x)\wedge D^{m-1}\wedge\omega_x^{n-m}}{dV_x}
 \ge g(x)S_m(D)^{(m-1)/m}
 \qquad\text{for every }D\in\Gamma_m(\omega_x).
\]
Fix such an $x$ with $g(x)>0$. For $s>0$ sufficiently large,
$D=(T-B)_{\rm ac}(x)+s\omega_x\in\Gamma_m(\omega_x)$.
As long as $D\in\Gamma_m(\omega_x)$, we have
\[
 S_m(D)
 \ge\frac{(T-B)_{\rm ac}(x)\wedge D^{m-1}
                 \wedge\omega_x^{n-m}}{dV_x}
 \ge g(x)S_m(D)^{(m-1)/m},
\]
and hence $S_m(D)\ge g(x)^m>0$, which is a uniform lower bound independent of $s$ ! Since $S_m$ vanishes on $\partial\Gamma_m(\omega_x)$,
$D$ stays in $\Gamma_m(\omega_x)$ as $s$ decreases to zero.
Thus $(T-B)_{\rm ac}(x)\in\Gamma_m(\omega_x)$.

Since $(T-B)_{\rm sing}=T_{\rm sing}\ge0$, we conclude that
$T-B$ is $m$-positive, i.e., $v\in\SH_m(X,\theta-B,\omega)$.
Applying \eqref{eq:hessian-linear-density} with $\theta$ replaced
by $\theta-B$ gives $H_{\theta-B,m}(v)\ge g^m\,dV$.
\end{proof}

Now suppose that $v\in\SH_m(X,\chi,\omega)$ has full mass, and put
$T=\chi+\ddc v$. For every $s>0$, Lemma~\ref{lem:mass} gives
\[
 \int_X H_{\chi+sB,m}(v)\le\int_X H_{\chi+sB,m}(V).
\]
By multilinearity, both sides are polynomials in $s$ with the same
constant term $M_\chi$. Comparing their linear terms (in $s$) gives
\begin{equation}\label{eq:hessian-mixed-mass-bound}
 \int_X\langle T^{m-1}\rangle\wedge B\wedge\omega^{n-m}\le J .
\end{equation}
By \eqref{eq:hessian-ac-identity},
$\bigl(H_{\chi+sB,m}(v)\bigr)_{\rm ac}=S_m(T_{\rm ac}+sB)\,dV$.
Comparing the linear terms, we have
\[
 \bigl(\langle T^{m-1}\rangle\wedge B\wedge\omega^{n-m}\bigr)_{\rm ac}
       =T_{\rm ac}^{m-1}\wedge B\wedge\omega^{n-m}.
\]
In particular,
\begin{equation}\label{eq:hessian-ac-mixed-bound}
 \int_X T_{\rm ac}^{m-1}\wedge B\wedge\omega^{n-m}\le J .
\end{equation}

\begin{lemma}\label{lem:hessian-pointwise-bound}
Fix $x\in X$ and let $A\in\Gamma_m(\omega_x)$,
$B\in\overline{\Gamma_m(\omega_x)}$. Put
$k=A^{m-1}\wedge B\wedge\omega_x^{n-m}/dV_x$.
If $t\ge0$ and $S_m(A)-mtk>0$, then
\[
 A-tB\in\Gamma_m(\omega_x),\qquad
 S_m(A-tB)\ge S_m(A)-mtk .
\]
\end{lemma}

\begin{proof}
The derivative of $S_m(A-sB)$ at $s=0$ is $-mk$.
As long as $A-sB$ remains in $\Gamma_m(\omega_x)$, we can compute that
\[
 \frac{d^2}{ds^2}S_m(A-sB)
 =m(m-1)\frac{(A-sB)^{m-2}\wedge B^2\wedge\omega_x^{n-m}}{dV_x}
 \ge0,
\]
which implies that $\frac{d}{ds}S_m(A-sB)\ge-mk$ for such $s>0$. Integrating gives $S_m(A-sB)\ge S_m(A)-msk$. The right-hand side is positive for $0\le s\le t$ because $k\ge0$. Since $S_m$ vanishes on $\partial\Gamma_m(\omega_x)$, $A-sB$ stays in $\Gamma_m(\omega_x)$ throughout this interval.
\end{proof}

\subsection{Construction of a subsolution}

\begin{proof}[Proof of Theorem~\ref{th:hessian-subsolution}]
Consider the convex set
\[
 \mathcal C=\left\{v\in\SH_m(X,\chi,\omega):\int_Xv\,dV=0\right\},
\]
which is weakly compact in $L^1(X)$ by \eqref{eq:lone}.

\smallskip
\noindent\emph{Step 1. Reduction to finitely many test forms.}
By Corollary~\ref{cor:hessian-test-positivity} and the homogeneity
in $E$ of \eqref{eq:hessian-linear-density}, it suffices to find
$u\in\mathcal C$ such that
\begin{equation}\label{eq:hessian-target-linear}
 (\chi-B+\ddc u)\wedge E^{m-1}\wedge\omega^{n-m}
 \ge f^{1/m}\,dV,\qquad\forall\, E\in\Gamma_m(\omega),\,S_m(E)=1.
\end{equation}

To establish \eqref{eq:hessian-target-linear}, it suffices to prove the following claim.
Let $U_1,\ldots,U_N$ be arbitrary coordinate balls in $X$.
For each $1\le i\le N$, let $E_i\in\Gamma_m(\omega)$ be a smooth
real $(1,1)$-form on $U_i$ with $S_m(E_i)=1$, and let
$\eta_i\in C_c^\infty(U_i)$ be nonnegative. Set
\[
 G=\sum_{i=1}^N\eta_i E_i^{m-1}\wedge\omega^{n-m}.
\]
Then there exists $v\in\mathcal C$ such that
\begin{equation}\label{eq:hessian-separation}
 \int_X(\chi+\ddc v)\wedge G
 \ge \int_X B\wedge G
 +\int_X\Bigl(\sum_{i=1}^N\eta_i\Bigr)f^{1/m}\,dV.
\end{equation}

Indeed, for every pair $(E,\eta)$ as above, it is clear that the inequality
\[
 \int_X\eta(\chi-B+\ddc v)\wedge E^{m-1}\wedge\omega^{n-m}
 \ge\int_X\eta f^{1/m}\,dV
\]
defines a (weakly) closed subset $F_{\eta,E}$ of $\mathcal C$, which is also strongly $L^1$-closed since the two topology coincides on $\mathcal C$. Suppose that there is no $u\in\mathcal C$ satisfying
\eqref{eq:hessian-target-linear} for all such $E$, then we have $\bigcap_{\eta,E}F_{\eta,E}=\emptyset$. 
By the strong $L^1$ compactness of $\mathcal C$, there exist finitely many
$E_i$ and $\eta_i$ such that $\bigcap_{i}F_{\eta_i,E_i}=\emptyset$, which means that
\[
 L_i(v):=\int_X\eta_i(\chi-B+\ddc v)\wedge E_i^{m-1}
                   \wedge\omega^{n-m}
          -\int_X\eta_i f^{1/m}\,dV\ge0,\qquad 1\le i\le N,
\]
have no common solution in $\mathcal C$.

Since each $L_i$ is continuous and linear in $v$, the set
\[
 \bigl\{(L_1(v),\ldots,L_N(v)):v\in\mathcal C\bigr\}
\]
is compact and convex in $\mathbb R^N$ and is disjoint from
$[0,\infty)^N$. By the Hahn--Banach theorem (or strong separation of convex sets), there exist $\lambda_1,\ldots,\lambda_N\in\mathbb R$ such that, there exist
$\lambda_1,\ldots,\lambda_N\in\mathbb R$ such that
\[
 \sup_{v\in\mathcal C}\sum_{i=1}^N\lambda_iL_i(v)
 <\inf_{y\in[0,\infty)^N}\sum_{i=1}^N\lambda_i y_i.
\]
Clearly, $\lambda_i\ge0$ for all $i$ and the right-hand side is zero. But on the other hand, \eqref{eq:hessian-separation} applied with $\lambda_i\eta_i$ gives some $v\in\mathcal C$ with
$\sum_{i=1}^N\lambda_iL_i(v)\ge0$, a contradiction, hence the claim follows.
\enlargethispage{2\baselineskip}

\smallskip
\noindent\emph{Step 2. The auxiliary Hessian equation.}
We now prove \eqref{eq:hessian-separation}.
Fix $E_i,\eta_i$ and $G$ as in Step~1.
For every $x\in X$ and $D\in\overline{\Gamma_m(\omega_x)}$,
G{\aa}rding's inequality and $S_m(E_i)=1$ give
\begin{equation}\label{eq:hessian-test-garding}
\begin{aligned}
 D\wedge G
 &=\sum_{i=1}^N\eta_i D\wedge E_i^{m-1}\wedge\omega^{n-m}\\
 &\ge\sum_{i=1}^N\eta_i S_m(D)^{1/m}S_m(E_i)^{(m-1)/m}\,dV\\
 &=\Bigl(\sum_{i=1}^N\eta_i\Bigr)S_m(D)^{1/m}\,dV.
\end{aligned}
\end{equation}
In particular, $B\wedge G\ge0$. If $B\wedge G\not\equiv0$,
rescaling all the $\eta_i$ by $(\int_X B\wedge G)^{-1}$,
we may assume that
\[
 B\wedge G=h\,dV,\qquad h\ge0,\qquad\int_Xh\,dV=1.
\]
If $B\wedge G\equiv0$, take $h=1/\operatorname{Vol}_\omega(X)$.

By \eqref{eq:hessian-subsolution-condition}, we have $M_\chi-\int_X f\,dV\ge mJ\ge0.$
Since
\[
 \int_X\left[f+\left(M_\chi-\int_X f\,dV\right)h\right]dV=M_\chi,
\]
we can use Theorem~\ref{prop:exist} to find $v\in\mathcal C$
solving
\begin{equation}\label{eq:hessian-auxiliary-density}
 H_{\chi,m}(v)
 =\left[f+\left(M_\chi-\int_X f\,dV\right)h\right]dV.
\end{equation}
Put $T=\chi+\ddc v$. By Lemma~\ref{lem:hessian-linear-density},
in particular \eqref{eq:hessian-ac-identity}, we have
\[
 S_m(T_{\rm ac})
 =f+\left(M_\chi-\int_X f\,dV\right)h
 \ge f+mJh>0\qquad\text{a.e.}
\]
Hence $T_{\rm ac}(x)\in\Gamma_m(\omega_x)$ almost everywhere.

If $B\wedge G\equiv0$, using \eqref{eq:hessian-test-garding}
and $T_{\rm sing}\wedge G\ge0$, we obtain
\[
 \int_X T\wedge G
 \ge\int_X T_{\rm ac}\wedge G
 \ge\int_X\Bigl(\sum_{i=1}^N\eta_i\Bigr)f^{1/m}\,dV,
\]
which proves \eqref{eq:hessian-separation}.
We may thus assume that $B\wedge G=h\,dV$ with $\int_Xh\,dV=1$.

Write $k\,dV=T_{\rm ac}^{m-1}\wedge B\wedge\omega^{n-m}$.
Since $v$ has full mass, by \eqref{eq:hessian-ac-mixed-bound}, we get that
\[
 k\ge0\quad\text{a.e.},\qquad
 \int_X k\,dV\le J.
\]
We first show that $k>0$ almost everywhere on $\{h>0\}$.
Indeed, fix a point $x$ where $T_{\rm ac}(x)\in\Gamma_m(\omega_x)$
and $h(x)>0$. If $k(x)=0$, then for every $t\ge0$,
\[
 S_m(T_{\rm ac})-mtk=S_m(T_{\rm ac})>0.
\]
By Lemma~\ref{lem:hessian-pointwise-bound},
$T_{\rm ac}-tB\in\Gamma_m(\omega_x)$ for every $t\ge0$.
Pairing with $G$ gives
\[
 T_{\rm ac}\wedge G\ge tB\wedge G=th\,dV,
 \qquad t\ge0,
\]
a contradiction as $t\to+\infty$. In particular,
$J\ge\int_X k\,dV>0$.

Now at almost every point of $\{h>0\}$, we have
\[
 S_m(T_{\rm ac})-m\frac{Jh}{k}k
 =S_m(T_{\rm ac})-mJh\ge f>0.
\]
Applying Lemma~\ref{lem:hessian-pointwise-bound} again
with $t=Jh/k$, we obtain
\[
 T_{\rm ac}-\frac{Jh}{k}B\in\Gamma_m(\omega),\qquad
 S_m\!\left(T_{\rm ac}-\frac{Jh}{k}B\right)\ge f.
\]
Consequently, \eqref{eq:hessian-test-garding} gives
\[
 \left(T_{\rm ac}-\frac{Jh}{k}B\right)\wedge G
 \ge\Bigl(\sum_{i=1}^N\eta_i\Bigr)f^{1/m}\,dV,
\]
i.e.,
\begin{equation}\label{eq:hessian-test-bound}
 T_{\rm ac}\wedge G
 \ge\Bigl(\sum_{i=1}^N\eta_i\Bigr)f^{1/m}\,dV
       +J\frac{h^2}{k}\,dV.
\end{equation}
On $\{h=0\}$, the same inequality follows directly from
\eqref{eq:hessian-test-garding}, with $h^2/k$ defined to be zero
there.

Finally, using $T_{\rm sing}\wedge G\ge0$ and the Cauchy--Schwarz
inequality, we can write
\[
\begin{aligned}
 &\int_X(\chi+\ddc v)\wedge G
       -\int_X\Bigl(\sum_{i=1}^N\eta_i\Bigr)f^{1/m}\,dV\\
 &\qquad\ge J\int_{\{h>0\}}\frac{h^2}{k}\,dV\\
 &\qquad\ge J\frac{\left(\int_{\{h>0\}}h\,dV\right)^2}
                       {\int_{\{h>0\}}k\,dV}\\
 &\qquad\ge\frac{J}{\int_X k\,dV}
 \ge1=\int_X B\wedge G.
\end{aligned}
\]
This proves \eqref{eq:hessian-separation}. By Step~1 we obtain
$u\in\SH_m(X,\chi-B,\omega)$ with $H_{\chi-B,m}(u)\ge f\,dV$.
Replacing $u$ by $u-\sup_Xu$ gives the required normalization.
\end{proof}

\section{Geometric applications}
\label{sec:hessian-geometry}

We keep the assumptions on $(X,\omega)$ and $m$ from
Section~\ref{sec:hessian-subsolutions}. We denote the $m$-pseudoeffective,
$m$-big, $m$-positive and $m$-nef cones, respectively, by
\[
\begin{aligned}
 \operatorname{Psef}_m
  &=\{[\chi]\in H^{1,1}(X,\mathbb R):\SH_m(X,\chi,\omega)\ne\varnothing\},\\
 \operatorname{Big}_m&=\operatorname{Int}\operatorname{Psef}_m,\\
 \mathcal K_m
  &=\{[\chi]\in H^{1,1}(X,\mathbb R):
        [\chi]\text{ contains a smooth closed form in }\Gamma_m(\omega)\},\\
 \operatorname{Nef}_m&=\overline{\mathcal K_m}.
\end{aligned}
\]
Recently, there has been much progress in the study of
$m$-positive cones and its related numerical criterion.
See, e.g., \cite{CNX26,FLZZ26a} and the references therein.

With respect to the natural pairing
\[
 \alpha\cdot\ell:=\int_X\alpha\wedge\ell,
 \qquad
 \alpha\in H^{1,1}(X,\mathbb R),\
 \ell\in H^{n-1,n-1}(X,\mathbb R),
\]
the dual of a cone $\mathcal E\subset H^{1,1}(X,\mathbb R)$ is defined by
\[
 \mathcal E^\vee
 :=\{\ell\in H^{n-1,n-1}(X,\mathbb R):
       \alpha\cdot\ell\ge0\text{ for all }\alpha\in\mathcal E\}.
\]

Given a class $\alpha\in H^{1,1}(X,\mathbb R)$,
we fix a smooth closed representative $\chi_\alpha$. For $\alpha\in\operatorname{Psef}_m$, we set
$V_\alpha=V_{\chi_\alpha,m}$. Since the product below is closed by
Lemma~\ref{lem:hessian-product-closed}, we may define
\[
 \Theta_\alpha
 :=\big[\langle(\chi_\alpha+\ddc V_\alpha)^{m-1}\rangle
                  \wedge\omega^{n-m}\big]
 \in H^{n-1,n-1}(X,\mathbb R).
\]
We denote the Hessian mass of $V_\alpha$ by
$M_\alpha=\int_X H_{\chi_\alpha,m}(V_\alpha)$, 
 set $M_\alpha=0$ outside $\operatorname{Psef}_m$.

Both $M_\alpha$ and $\Theta_\alpha$ are independent of the choice of
$\chi_\alpha$. Indeed, after absorbing a smooth change of representative
into the potential, the two envelopes have the same singularity type.
Thus $M_\alpha$ is unchanged by Lemma~\ref{lem:mass}, and
$\kappa\cdot\Theta_\alpha$ is unchanged for every K\"ahler class
$\kappa$ by Lemma~\ref{lem:hessian-mixed-monotonicity}.
Such classes span $H^{1,1}(X,\mathbb R)$. By homogeneity, for $\alpha\in\operatorname{Psef}_m$,
\begin{equation}\label{eq:hessian-homogeneity}
 M_{r\alpha}=r^m M_\alpha,\qquad
 \Theta_{r\alpha}=r^{m-1}\Theta_\alpha\qquad(r>0).
\end{equation}

\subsection{Characterization of \texorpdfstring{$(\omega,m)$}{(omega,m)}-big classes}
\label{sec:big}

We equip the finite-dimensional vector space $H^{1,1}(X,\mathbb{R})$ with its canonical topology. For any smooth closed real $(1,1)$-form $\chi$, a neighborhood basis of $[\chi]$ is given by the sets
\[
\bigl\{\, [\chi+\eta] : -\varepsilon\omega < \eta < \varepsilon\omega \,\bigr\} \qquad (\varepsilon > 0),
\]
where $\eta$ ranges over all smooth closed real $(1,1)$-forms on $X$.

Our first application of Theorem~\ref{th:hessian-subsolution} shows
that $\operatorname{Big}_m$ consists precisely of the classes of
positive Hessian mass.

\begin{theorem}[$=$ Theorem~\ref{th:big}]\label{th:big-body}
Let $(X,\omega)$ be a compact connected K\"ahler manifold, $1<m<n$,
and let $\chi$ be a smooth closed real $(1,1)$-form with
$\SH_m(X,\chi,\omega)\ne\varnothing$. The following are equivalent:
\begin{enumerate}[(i)]
\item $M_\chi=\int_X H_{\chi,m}(V)>0$.
\item $\SH_m(X,\chi-\delta\omega,\omega)\ne\varnothing$ for some $\delta>0$.
\item $[\chi]\in\operatorname{Int}\operatorname{Psef}_m$.
\end{enumerate}
\end{theorem}

\begin{proof}
\emph{(ii) $\Longleftrightarrow$ (iii).}
If $[\chi]$ is in the interior of $\operatorname{Psef}_m$, then $[\chi]-\delta[\omega]$ is in the cone
for all sufficiently small $\delta>0$.
Conversely, if $[\chi]-\delta[\omega]\in\operatorname{Psef}_m$, then for every
$\eta$ with $-\delta\omega<\eta<\delta\omega$, we have
\[
 [\chi]+[\eta]=[\chi-\delta\omega]+[\eta+\delta\omega]
             \in\operatorname{Psef}_m.
\]
Thus $[\chi]$ lies in the interior of $\operatorname{Psef}_m$.

\smallskip
\noindent\emph{(ii) $\Rightarrow$ (i).}
Take $\tau\in\SH_m(X,\chi-\delta\omega,\omega)$. By multilinearity (Lemma~\ref{lem:max-mixed}) and the monotonicity of the total mass (Lemma~\ref{lem:mass}), we have
\[
 M_\chi\ge\int_X H_{\chi,m}(\tau)
 \ge\delta^m\int_X\omega^n>0.
\]

\smallskip
\noindent\emph{(i) $\Rightarrow$ (ii).}
Choose $\delta>0$ so small that
$M_\chi-m\delta[\omega]\cdot\Theta_{[\chi]}>0$.
Apply Theorem~\ref{th:hessian-subsolution} with $B=\delta\omega$ and
the constant function
\[
 f=\frac{M_\chi-m\delta[\omega]\cdot\Theta_{[\chi]}}{\int_X dV}.
\]
It is easy to check that
\[
\begin{aligned}
 mJ+\int_X f\,dV
 &=m\int_X\langle(\chi+\ddc V)^{m-1}\rangle
                 \wedge B\wedge\omega^{n-m}
   +\int_X f\,dV\\
 &=m\delta[\omega]\cdot\Theta_{[\chi]}+\int_X f\,dV=M_\chi,
\end{aligned}
\]
which gives $u\in\SH_m(X,\chi-\delta\omega,\omega)$.
\end{proof}

To pass from $m$-positive to $m$-nef classes in the Morse inequality,
we need the continuity of the Hessian mass up to the boundary of
$\operatorname{Big}_m$.

\begin{lemma}\label{lem:hessian-volume-concavity}
The cone $\operatorname{Psef}_m$ is closed and convex, $M$ is
continuous on $H^{1,1}(X,\mathbb R)$, and $F=M^{1/m}$ is concave
on $\operatorname{Psef}_m$.
\end{lemma}

\begin{proof}
For $\alpha\in\operatorname{Psef}_m$ and $a\ge0$, we first observe
that $M_\alpha\ge a^m\int_X dV$ if and only if there exists
$u\in\SH_m(X,\chi_\alpha,\omega)$ such that
\begin{equation}\label{eq:hessian-volume-superlevel}
 (\chi_\alpha+\ddc u)\wedge E^{m-1}\wedge\omega^{n-m}
 \ge a\,dV,\qquad \forall\,E\in\Gamma_m(\omega),\,S_m(E)=1.
\end{equation}

Indeed, if $M_\alpha>0$, we use Theorem~\ref{prop:exist} to solve
\[
 H_{\chi_\alpha,m}(u)=\frac{M_\alpha}{\int_XdV}\,dV\ge a^m\,dV,
\]
and \eqref{eq:hessian-volume-superlevel} follows from
Lemma~\ref{lem:hessian-linear-density}. The case $a=0$ is immediate.
Conversely, Lemma~\ref{lem:hessian-linear-density} and Lemma~\ref{lem:mass}
give
\[
 M_\alpha\ge\int_X H_{\chi_\alpha,m}(u)\ge a^m\int_XdV.
\]

Clearly, $\operatorname{Psef}_m$ is convex. By the linearity of
\eqref{eq:hessian-volume-superlevel} in $\chi_\alpha+\ddc u$,
the set $\{F\ge1\}$ is also convex.
For $\alpha,\beta\in\operatorname{Big}_m$, it contains both
$\alpha/F(\alpha)$ and $\beta/F(\beta)$, hence also their convex
combination
\[
 \frac{\alpha+\beta}{F(\alpha)+F(\beta)}
 =
 \frac{F(\alpha)}{F(\alpha)+F(\beta)}\frac{\alpha}{F(\alpha)}
 +
 \frac{F(\beta)}{F(\alpha)+F(\beta)}\frac{\beta}{F(\beta)}.
\]
By the positive homogeneity of $F$ in \eqref{eq:hessian-homogeneity},
we have $F(\alpha+\beta)\ge F(\alpha)+F(\beta)$.
Thus $F$ is concave and continuous on the open convex cone
$\operatorname{Big}_m$.

Now, assume that $\alpha_j\in\operatorname{Psef}_m$ converge to $\alpha$
with $M_{\alpha_j}\ge a^m\int_XdV$ for some $a\ge0$.
Choose smooth closed representatives $\chi_j\in\alpha_j$ converging
smoothly to $\chi_\alpha$, and take
$u_j\in\SH_m(X,\chi_j,\omega)$ satisfying
\eqref{eq:hessian-volume-superlevel} with $\sup_Xu_j=0$.
Since $\chi_j\le C\omega$ uniformly, we have
$u_j\in\SH_m(X,C\omega,\omega)$. Passing to a subsequence, we may
assume that
\[
 u_j\to u\quad\text{in }L^1(X),\qquad
 \chi_j+\ddc u_j\rightharpoonup\chi_\alpha+\ddc u.
\]
In particular, $u\in\SH_m(X,\chi_\alpha,\omega)$.
For every smooth $E\in\Gamma_m(\omega)$ on a coordinate ball $U$
with $S_m(E)=1$ and every test function $0\le\eta\in C_c^\infty(U)$,
we have
\[
\begin{aligned}
 &\int_U\eta(\chi_\alpha+\ddc u)\wedge E^{m-1}\wedge\omega^{n-m}\\
 &\qquad=\lim_{j\to\infty}
 \int_U\eta(\chi_j+\ddc u_j)\wedge E^{m-1}\wedge\omega^{n-m}
 \ge a\int_U\eta\,dV.
\end{aligned}
\]
Hence \eqref{eq:hessian-volume-superlevel} holds for $u$ and
$M_\alpha\ge a^m\int_XdV$.

The case $a=0$ shows that $\operatorname{Psef}_m$
is closed, whereas the case $a>0$ shows that
$M$ is upper semicontinuous.
Since $F=M^{1/m}$ and $F$ is concave on $\operatorname{Big}_m$, we deduce that $M$ is continuous on $\operatorname{Big}_m$.
Outside $\operatorname{Big}_m$, we have $M=0$ by Theorem~\ref{th:big-body}. This implies the continuity of $M$ by its upper semi-continuity and $M\ge0$.

Finally, for $\alpha,\beta\in\operatorname{Psef}_m$, apply the concavity of $F$
to $\alpha+\varepsilon[\omega]$ and $\beta+\varepsilon[\omega]$
and let $\varepsilon\downarrow0$ to obtain the concavity of $F$
on $\operatorname{Psef}_m$.
\end{proof}

\subsection{The transcendental Morse inequality for Hessian masses}
\label{sec:hessian-morse}

We apply Theorem~\ref{th:hessian-subsolution} with
$f$ constant and chosen so that equality holds in
\eqref{eq:hessian-subsolution-condition}.

\begin{theorem}[$=$ Theorem~\ref{intro:hessian-morse}]\label{th:hessian-morse}
Let $\alpha\in\operatorname{Big}_m$ and $\beta\in\operatorname{Nef}_m$.
For every $t\ge0$,
\begin{equation}\label{eq:hessian-big-morse}
 \int_X H_{\chi_{\alpha-t\beta},m}(V_{\alpha-t\beta})
 \ge \int_X H_{\chi_\alpha,m}(V_\alpha)-mt\,\beta\cdot\Theta_\alpha.
\end{equation}
In particular, if $\alpha,\beta\in\operatorname{Nef}_m$, then
\begin{equation}\label{eq:hessian-nef-morse}
 \int_X H_{\chi_{\alpha-\beta},m}(V_{\alpha-\beta})
 \ge\int_X\alpha^m[\omega]^{n-m}
       -m\int_X\alpha^{m-1}\beta[\omega]^{n-m}.
\end{equation}
\end{theorem}

\begin{proof}
The case $t=0$ is immediate. For $t>0$, replacing $\beta$ by
$t\beta$ reduces the proof to $t=1$.
We first consider the case $\beta\in\mathcal K_m$.
Since the assertion is immediate if $M_\alpha-m\beta\cdot\Theta_\alpha
\le0$, we may assume that
\[
 f:=\frac{M_\alpha-m\beta\cdot\Theta_\alpha}{\int_XdV}>0.
\]
Take a smooth closed form $B\in\beta$ with $B\in\Gamma_m(\omega)$.
As in the proof of Theorem~\ref{th:big-body}, we verify
\eqref{eq:hessian-subsolution-condition} by writing
\[
\begin{aligned}
 mJ+\int_X f\,dV
 &=m\int_X\langle(\chi_\alpha+\ddc V_\alpha)^{m-1}\rangle
                 \wedge B\wedge\omega^{n-m}
   +\int_X f\,dV\\
 &=m\beta\cdot\Theta_\alpha+\int_X f\,dV=M_\alpha.
\end{aligned}
\]
Thus Theorem~\ref{th:hessian-subsolution} gives
$u\in\SH_m(X,\chi_\alpha-B,\omega)$ such that
$H_{\chi_\alpha-B,m}(u)\ge f\,dV$.
By Lemma~\ref{lem:mass}, we obtain
\begin{equation}\label{eq:hessian-morse-positive}
 M_{\alpha-\beta}\ge\int_X H_{\chi_\alpha-B,m}(u)
 \ge\int_X f\,dV=M_\alpha-m\beta\cdot\Theta_\alpha.
\end{equation}

For general $\beta\in\operatorname{Nef}_m$, we have
$\beta+\varepsilon[\omega]\in\mathcal K_m$ for every $\varepsilon>0$.
By Lemma~\ref{lem:hessian-volume-concavity} and
\eqref{eq:hessian-morse-positive},
\[
\begin{aligned}
 M_{\alpha-\beta}
 &=\lim_{\varepsilon\downarrow0}
       M_{\alpha-\beta-\varepsilon[\omega]}\\
 &\ge\lim_{\varepsilon\downarrow0}
       \bigl(M_\alpha-m(\beta+\varepsilon[\omega])
                          \cdot\Theta_\alpha\bigr)\\
 &=M_\alpha-m\beta\cdot\Theta_\alpha.
\end{aligned}
\]
This proves \eqref{eq:hessian-big-morse}.

Now let $\alpha,\beta\in\operatorname{Nef}_m$ and set
\[
 \alpha_\varepsilon=\alpha+\varepsilon[\omega]\in\mathcal K_m,
 \qquad
 \beta_\varepsilon=\beta+\varepsilon[\omega]\in\mathcal K_m.
\]
Choosing $\chi_{\alpha_\varepsilon}\in\Gamma_m(\omega)$, we have
$V_{\alpha_\varepsilon}=0$ and hence
\[
 M_{\alpha_\varepsilon}
 =\int_X\alpha_\varepsilon^m[\omega]^{n-m},\qquad
 \Theta_{\alpha_\varepsilon}
 =\alpha_\varepsilon^{m-1}[\omega]^{n-m}.
\]
Applying \eqref{eq:hessian-big-morse}, we obtain
\[
\begin{aligned}
 M_{\alpha-\beta}
 &=M_{\alpha_\varepsilon-\beta_\varepsilon}\\
 &\ge M_{\alpha_\varepsilon}
       -m\beta_\varepsilon\cdot\Theta_{\alpha_\varepsilon}\\
 &=\int_X\alpha_\varepsilon^m[\omega]^{n-m}
       -m\int_X\alpha_\varepsilon^{m-1}
                    \beta_\varepsilon[\omega]^{n-m}.
\end{aligned}
\]
Letting $\varepsilon\downarrow0$ gives
\eqref{eq:hessian-nef-morse}.
\end{proof}

\subsection{Differentiability of the Hessian mass and cone duality}
\label{sec:hessian-duality}

For $m=n$, the $C^1$ regularity of the volume on the big cone of
numerical divisor classes was proved independently by
Boucksom--Favre--Jonsson \cite{BFJ09} and Lazarsfeld--Musta\c{t}\u{a}
\cite{LM09}. For arbitrary real $(1,1)$-classes, see
Boucksom's appendix to \cite{WN19} in the projective case and
\cite[Corollary~1.2]{Tos26} in the compact K\"ahler case.

The Morse inequality gives a lower bound for the mass of
$M_{\alpha-t\kappa}$, while multilinearity
gives the corresponding bound for $M_{\alpha+t\kappa}$. Together with
the concavity of $M^{1/m}$, these bounds yield the first variation
formula of $M$ and hence the following description of the dual cone.

\begin{theorem}[$=$ Theorem~\ref{intro:hessian-duality}]\label{th:hessian-duality}
The dual of the $m$-pseudoeffective cone is
\begin{equation}\label{eq:hessian-duality}
 \operatorname{Psef}_m^\vee
   =\overline{\{\Theta_\alpha:\alpha\in\operatorname{Big}_m\}} .
\end{equation}
Every interior point of this dual cone equals $\Theta_\alpha$ for some
$\alpha\in\operatorname{Big}_m$. On $\operatorname{Big}_m$ the function
$\alpha\mapsto\int_X H_{\chi_\alpha,m}(V_\alpha)$ is $C^1$ and, for every $\kappa\in H^{1,1}(X,\mathbb R)$, satisfies
\begin{equation}\label{eq:hessian-volume-derivative}
 \left.\frac{d}{ds}\right|_{s=0}\int_X H_{\chi_{\alpha+s\kappa},m}(V_{\alpha+s\kappa})
 =m\,\kappa\cdot\Theta_\alpha,\qquad
 \alpha\cdot\Theta_\alpha=\int_X H_{\chi_\alpha,m}(V_\alpha).
\end{equation}
\end{theorem}

\begin{proof}
Fix $\alpha\in\operatorname{Big}_m$ and a K\"ahler form $B$ representing a K\"ahler class $\kappa$.
For all sufficiently small $t>0$, multilinearity (Lemma~\ref{lem:max-mixed}) and
Lemma~\ref{lem:mass} give
\[
 M_{\alpha+t\kappa}
 \ge \int_X H_{\chi_\alpha+tB,m}(V_\alpha)
  \ge M_\alpha+mt\,\kappa\cdot\Theta_\alpha.
\]
Together with \eqref{eq:hessian-morse-positive},
this gives
\[
\begin{aligned}
\frac{F(\alpha)-F(\alpha-t\kappa)}{t}
&\le \frac{M_\alpha^{1/m}-(M_\alpha-mt\kappa\cdot\Theta_\alpha)^{1/m}}{t},\\[4pt]
\frac{F(\alpha+t\kappa)-F(\alpha)}{t}
&\ge \frac{(M_\alpha+mt\kappa\cdot\Theta_\alpha)^{1/m}-M_\alpha^{1/m}}{t}.
\end{aligned}
\]
Letting $t\downarrow0$, we have $\partial^-_\kappa F(\alpha)
 \le M_\alpha^{1/m-1}\,\kappa\cdot\Theta_\alpha
 \le \partial^+_\kappa F(\alpha)$ and hence $\partial_\kappa F(\alpha)
 =M_\alpha^{1/m-1}\,\kappa\cdot\Theta_\alpha$ thanks to the concavity of $F$. Consequently, $\partial_\kappa M_\alpha=m\,\kappa\cdot\Theta_\alpha$.
Moreover, the two bounds for $M_{\beta\pm t\kappa}$ give
\[
 \frac{M_\beta-M_{\beta-t\kappa}}{mt}
 \le \kappa\cdot\Theta_\beta
 \le \frac{M_{\beta+t\kappa}-M_\beta}{mt}
\]
whenever $\beta$ is sufficiently close to $\alpha$
and $t>0$ is sufficiently small.
We first let $\beta\to\alpha$ by continuity of $M=F^m$, and then let
$t\downarrow 0$.
 Since both bounds tend to $\kappa\cdot\Theta_\alpha$, we have 
$\kappa\cdot\Theta_\beta\longrightarrow\kappa\cdot\Theta_\alpha.$
As the K\"ahler classes span $H^{1,1}(X,\mathbb R)$,  and the partial derivatives in a basis of K\"ahler classes are continuous, thus  $M$ is $C^1$ on $\operatorname{Big}_m$.
For an arbitrary $\kappa\in H^{1,1}(X,\mathbb R)$, we have
\[
 \left.\frac{d}{ds}\right|_{s=0}
 \int_X H_{\chi_{\alpha+s\kappa},m}(V_{\alpha+s\kappa})
 =m\,\kappa\cdot\Theta_\alpha.
\]
Take $\kappa=\alpha$ and use the identity
$M_{(1+s)\alpha}=(1+s)^mM_\alpha$, we obtain
$\alpha\cdot\Theta_\alpha=M_\alpha$.
For $\beta\in\operatorname{Big}_m$, we have $F(\alpha+s\beta)\ge F(\alpha)+sF(\beta)$ for $s>0$.
Subtracting $F(\alpha)$, dividing by $s$ and letting $s\downarrow0$, we obtain
\[
 M_\alpha^{1/m-1}\,\beta\cdot\Theta_\alpha
 =\left.\frac{d}{ds}\right|_{s=0}F(\alpha+s\beta)
 \ge F(\beta)>0.
\]
For any $\beta\in\operatorname{Psef}_m$ and $\varepsilon>0$, we have
$\beta+\varepsilon[\omega]\in\operatorname{Big}_m$; applying the above bound
and letting $\varepsilon\downarrow 0$ yields $\beta\cdot\Theta_\alpha\ge 0$,
so $\Theta_\alpha\in\operatorname{Psef}_m^\vee$.

Conversely, fix $\ell\in\operatorname{Int}\operatorname{Psef}_m^\vee$. For any $0\ne\alpha\in\operatorname{Psef}_m$, choose $\gamma\in H^{n-1,n-1}(X,\mathbb R)$ such that $\alpha\cdot\gamma=1$. Since $\ell-\varepsilon\gamma\in
\operatorname{Psef}_m^\vee$ for all sufficiently small
$\varepsilon>0$, we have
\[
 \alpha\cdot\ell\ge\varepsilon\,\alpha\cdot\gamma
 =\varepsilon>0.
\] For every $\xi\in\operatorname{Psef}_m$ with $\xi\cdot\ell=1$, we have
\[
 1=\|\xi\|\left(\frac{\xi}{\|\xi\|}\cdot\ell\right)
 \ge \left(\min_{\substack{\zeta\in\operatorname{Psef}_m\\ \|\zeta\|=1}}
             \zeta\cdot\ell\right)\|\xi\|:=c_\ell\|\xi\|.
\]
We have $c_\ell>0$ because the unit vectors in
$\operatorname{Psef}_m$ form a compact set. Thus the slice
$\{\xi\in\operatorname{Psef}_m:\xi\cdot\ell=1\}$ is closed and bounded,
hence compact. Since $M$ is continuous, it attains a maximum there at
some $\alpha$. The slice contains the big class
$[\omega]/([\omega]\cdot\ell)$, so $M_\alpha>0$ and $\alpha$ is big.
For every $\gamma\in H^{1,1}(X,\mathbb R)$, the class
$(\alpha+t\gamma)/(1+t\,\gamma\cdot\ell)$ remains in the slice for
$|t|$ sufficiently small. It follows that
\[
 \begin{aligned}
 0&=\left.\frac{d}{dt}\right|_{t=0}
    \frac{M_{\alpha+t\gamma}}{(1+t\,\gamma\cdot\ell)^m}\\
 &=\left.\frac{d}{dt}\right|_{t=0}M_{\alpha+t\gamma}
    -mM_\alpha\,\gamma\cdot\ell
  =m\,\gamma\cdot(\Theta_\alpha-M_\alpha\ell).
 \end{aligned}
\]
Thus $\Theta_\alpha=M_\alpha\ell$, and
\eqref{eq:hessian-homogeneity} gives
$\Theta_{M_\alpha^{-1/(m-1)}\alpha}=\ell$. 

Now, we have proved that
\[
\operatorname{Int}\operatorname{Psef}_m^\vee
\subseteq\{\Theta_\alpha:\alpha\in\operatorname{Big}_m\}
\subseteq\operatorname{Psef}_m^\vee.
\]
It remains to show that $\operatorname{Int}\operatorname{Psef}_m^\vee$ is not empty. Since $m\ge2$, for any closed $m$-positive current
$T$ and any K\"ahler form $B$, we have
\[
 T\wedge B\wedge\omega^{n-2}\ge0.
\]
Hence $\operatorname{Psef}_m^\vee$ contains the nonempty
open set $\mathcal K\cdot[\omega]^{n-2}$ by the Hard Lefschetz
theorem, where $\mathcal K$ denotes the K\"ahler cone of $X$.
Since $\operatorname{Psef}_m^\vee$ is closed and convex with
nonempty interior, we obtain
\[
 \operatorname{Psef}_m^\vee
 =\overline{\operatorname{Int}\operatorname{Psef}_m^\vee}
 =\overline{\{\Theta_\alpha:\alpha\in\operatorname{Big}_m\}}.
\]
This proves \eqref{eq:hessian-duality}.
\end{proof}

Cao and Tosatti \cite[Theorem~1.1]{CT26} deduced local $C^{1,1}$
regularity of the volume from the transcendental Morse inequality
and the first variation formula. In our setting, the estimates in
K\"ahler directions give a quadratic bound for the remainder in the
first-order expansion of $M^{1/m}$.

\begin{corollary}\label{cor:hessian-morse-c11}
The mass function $M$ is $C^{1,1}_{\rm loc}$ on $\operatorname{Big}_m$.
\end{corollary}

\begin{proof}
Let $K$ be a compact subset of $\operatorname{Big}_m$. By Theorem~\ref{th:hessian-duality} and the continuity of $M$, there exists $C>0$ such that
\[
 C^{-1}\le M_\alpha\le C,\qquad \|\Theta_\alpha\|\le C,
 \qquad\alpha\in K.
\]
For every sufficiently small K\"ahler class $\kappa$, by
multilinearity (Lemma~\ref{lem:max-mixed}), Lemma~\ref{lem:mass} and Theorem~\ref{th:hessian-morse}, we have
\[
 M_{\alpha+\kappa}\ge M_\alpha+m\kappa\cdot\Theta_\alpha,\qquad
 M_{\alpha-\kappa}\ge M_\alpha-m\kappa\cdot\Theta_\alpha.
\]
Applying Taylor's formula to $r^{1/m}$, we can write
\[
\begin{aligned}
 F(\alpha\pm\kappa)
 &\ge\bigl(M_\alpha\pm m\kappa\cdot\Theta_\alpha\bigr)^{1/m}\\
 &\ge F(\alpha)\pm M_\alpha^{1/m-1}\kappa\cdot\Theta_\alpha
       -C_K\|\kappa\|^2.
\end{aligned}
\]

For any sufficiently small $0\ne\gamma\in H^{1,1}(X,\mathbb R)$,
take $s=C_0\|\gamma\|$ with $C_0$ sufficiently large such that
$s[\omega]\pm\gamma$ are both K\"ahler classes.
By the concavity of $F$ (Lemma~\ref{lem:hessian-volume-concavity}),
\[
\begin{aligned}
 F(\alpha+\gamma)
 &\ge\frac12 F(\alpha+(s[\omega]+\gamma))
     +\frac12 F(\alpha-(s[\omega]-\gamma))\\
 &\ge F(\alpha)+M_\alpha^{1/m-1}\gamma\cdot\Theta_\alpha
       -C_K\|\gamma\|^2.
\end{aligned}
\]
On the other hand, by concavity of $F$ again and
\eqref{eq:hessian-volume-derivative}, we have
\[
 F(\alpha+\gamma)-F(\alpha)
 \le\left.\frac{d}{dt}\right|_{t=0}F(\alpha+t\gamma)
 =M_\alpha^{1/m-1}\gamma\cdot\Theta_\alpha.
\]
Combining the above two inequalities gives
\begin{equation}\label{eq:hessian-quadratic-remainder}
 0\le F(\alpha)+M_\alpha^{1/m-1}\gamma\cdot\Theta_\alpha
       -F(\alpha+\gamma)\le C_K\|\gamma\|^2.
\end{equation}

Let $\alpha,\beta\in K$ with $r=\|\beta-\alpha\|>0$
sufficiently small. For any unit vector
$e\in H^{1,1}(X,\mathbb R)$, applying
\eqref{eq:hessian-quadratic-remainder} at $\beta$ and $\alpha$, we obtain
\[
\begin{aligned}
 rM_\beta^{1/m-1}e\cdot\Theta_\beta-C_Kr^2
 &\le F(\beta+re)-F(\beta)\\
 &\le rM_\alpha^{1/m-1}e\cdot\Theta_\alpha+C_Kr^2.
\end{aligned}
\]
Dividing by $r$ and taking the supremum over all unit vectors
$e$, we obtain
\[
 \big\|M_\beta^{1/m-1}\Theta_\beta
       -M_\alpha^{1/m-1}\Theta_\alpha\big\|
 \le 2C_K\|\beta-\alpha\|.
\]
Since $M=F^m$, the desired regularity follows.
\end{proof}

Combining Theorems~\ref{th:hessian-morse} and~\ref{th:hessian-duality}, we establish the
following criterion for the bigness of a difference class.

\begin{corollary}\label{cor:hessian-morse-big}
Let $\alpha\in\operatorname{Big}_m$ and $\beta\in\operatorname{Nef}_m$. Then
\[
 \{t\ge0:mt\,\beta\cdot\Theta_\alpha<M_\alpha\}
 \subseteq\{t\ge0:\alpha-t\beta\in\operatorname{Big}_m\}
 \subseteq\{t\ge0:t\,\beta\cdot\Theta_\alpha<M_\alpha\}.
\]
In particular, for $\alpha,\beta\in\operatorname{Nef}_m$,
\[
 \int_X\alpha^m[\omega]^{n-m}>m\int_X\alpha^{m-1}\beta[\omega]^{n-m}
 \quad\Longrightarrow\quad\alpha-\beta\in\operatorname{Big}_m.
\]
\end{corollary}

\begin{proof}
For the first inclusion, if $mt\,\beta\cdot\Theta_\alpha<M_\alpha$,
then \eqref{eq:hessian-big-morse} gives
\[
 M_{\alpha-t\beta}\ge M_\alpha-mt\,\beta\cdot\Theta_\alpha>0.
\]
Thus $\alpha-t\beta\in\operatorname{Big}_m$ by
Theorem~\ref{th:big-body}.

For the second inclusion, assume $\alpha-t\beta\in\operatorname{Big}_m$.
Then $\alpha-t\beta-\varepsilon\alpha\in\operatorname{Psef}_m$
for some $\varepsilon>0$ since $\operatorname{Big}_m$ is open. Since
$\Theta_\alpha\in\operatorname{Psef}_m^\vee$ and
$\alpha\cdot\Theta_\alpha=M_\alpha$ by
Theorem~\ref{th:hessian-duality}, we have
\[
 M_\alpha-t\,\beta\cdot\Theta_\alpha
 =(\alpha-t\beta)\cdot\Theta_\alpha
 \ge\varepsilon M_\alpha>0.
\]

Finally, if $\alpha,\beta\in\operatorname{Nef}_m$ and $ \int_X\alpha^m[\omega]^{n-m}>m\int_X\alpha^{m-1}\beta[\omega]^{n-m}$, then Theorem~\ref{th:hessian-morse} gives
\[
 M_{\alpha-\beta}
 \ge\int_X\alpha^m[\omega]^{n-m}
 -m\int_X\alpha^{m-1}\beta[\omega]^{n-m}>0,
\]
which yields that
$\alpha-\beta\in\operatorname{Big}_m$ thanks to Theorem~\ref{th:big-body}.
\end{proof}

\end{document}